\documentclass[a4paper,11pt]{article}
\usepackage[T1]{fontenc}
\usepackage{lmodern}
\usepackage[expansion=false]{microtype}
\usepackage[hmargin=27mm,vmargin=26mm]{geometry}
\usepackage{amsmath,amssymb,amsthm,mathtools}
\usepackage{enumitem,needspace,etoolbox}
\usepackage{xcolor}
\usepackage{tikz}
\definecolor{ink}{RGB}{24,61,106}
\usepackage[colorlinks=true,linkcolor=blue,citecolor=red,urlcolor=blue,hypertexnames=false]{hyperref}
\hypersetup{pdftitle={Ptolemy inequalities and upper curvature bounds},pdfauthor={Zhe-Feng Xu}}
\allowdisplaybreaks[2]
\setlist[enumerate]{label=\textup{(\roman*)},leftmargin=2.2em,topsep=4pt,itemsep=2pt}

\newtheorem{theorem}{Theorem}[section]
\newtheorem{proposition}[theorem]{Proposition}
\newtheorem{lemma}[theorem]{Lemma}
\newtheorem{corollary}[theorem]{Corollary}
\numberwithin{equation}{section}
\newcommand{\R}{\mathbb R}
\newcommand{\CAT}{\mathrm{CAT}}
\newcommand{\diam}{\operatorname{diam}}
\newcommand{\Lip}{\operatorname{Lip}}
\newcommand{\PT}{\mathrm{PT}}
\newcommand{\avg}[1]{\langle #1\rangle}
\newcommand{\eps}{\varepsilon}

\newcommand{\dd}{\,\mathrm{d}}

\renewcommand{\d}{\mathsf{d}}
\newcommand{\arxiv}[1]{\href{https://arxiv.org/abs/#1}{\mbox{arXiv:#1}}}
\BeforeBeginEnvironment{theorem}{\Needspace{3\baselineskip}}
\BeforeBeginEnvironment{proposition}{\Needspace{3\baselineskip}}
\BeforeBeginEnvironment{lemma}{\Needspace{3\baselineskip}}
\BeforeBeginEnvironment{corollary}{\Needspace{3\baselineskip}}

\title{\textbf{Ptolemy inequalities and upper curvature bounds}}
 \author{Zhe-Feng Xu\thanks{SISSA, Via Bonomea 265, 34136 Trieste, Italy.
 E-mail: \href{mailto:zxu@sissa.it}{\texttt{zxu@sissa.it}}.}}
\date{\today}

\begin{document}
\maketitle
\vspace{-1.5em}
\begin{abstract}
In this paper, we prove that for every $\kappa<0$,  a geodesic metric space is $\CAT(\kappa)$ if and only if it satisfies the $\PT_\kappa$ condition. This answers a question of Miao and Schroeder \cite{MSH}. For $\kappa=0$, we characterize $\CAT(0)$ spaces among geodesic Ptolemy spaces in terms of the convergence of approximate midpoints. In particular, every locally compact geodesic Ptolemy space is $\CAT(0)$. This answers affirmatively the question raised for proper spaces by Foertsch and Schroeder \cite{FS}. The same conclusion holds for complete geodesic Ptolemy spaces whose compact subsets are finite dimensional. A key ingredient of the proof is a universal quadratic growth estimate derived from the qualitative convergence of approximate midpoints.
\end{abstract}

\section{Introduction}

A metric space $(X,\d)$ is called a \emph{Ptolemy space}, or \emph{Ptolemaic}, if
\begin{equation}\label{Ptolemy inequality}
 \d(x_1,x_3)\d(x_2,x_4)\leq \d(x_1,x_2)\d(x_3,x_4)+\d(x_1,x_4)\d(x_2,x_3)
\end{equation}
for all $x_1,x_2,x_3,x_4\in X$.  In fact, every $\CAT(0)$ space is Ptolemaic, since every four-point configuration in a $\CAT(0)$ space admits a subembedding into the Euclidean plane (see \cite{BH, Res}).  Throughout this paper we use the triangle comparison definition of $\CAT(\kappa)$ as in \cite[Chapter~II.1]{BH}, without assuming completeness.

It is natural to ask whether the converse holds for geodesic spaces. In general, the answer is negative. Consider the four-point space $\{a,b,x,y\}$ with $\d(a,b)=2$ and all other nonzero distances equal to $1$ \cite[Section~3]{BFW}. It satisfies \eqref{Ptolemy inequality}, while
$x$ and $y$ are distinct midpoints of $a,b$. By the embedding theorem of Foertsch, Lytchak and Schroeder \cite[Theorem~1.1]{FLS}, this four-point space can be isometrically embedded into a complete geodesic Ptolemy space. Such a space cannot be $\CAT(0)$.

\medskip
\noindent\textbf{Negative curvature.}
Consider now the analogue of \eqref{Ptolemy inequality} in negative curvature. For $c\geq0$ set
\[
 s_c(r):=
 \begin{cases}
  \dfrac{2}{c}\sinh\!\left(\dfrac{cr}{2}\right)&\text{if }c>0,\\[4pt]r&\text{if }c=0.
 \end{cases}
\]
Following Miao and Schroeder \cite{MSH}, we say that $X$ is a \emph{$\PT_{-c^2}$-space} if, writing $\d_{ij}:=\d(x_i,x_j)$, we have
\begin{equation}\label{PT condition}
 s_c(\d_{13})s_c(\d_{24})\leq s_c(\d_{12})s_c(\d_{34})+s_c(\d_{14})s_c(\d_{23})
\end{equation}
for all $x_1,x_2,x_3,x_4\in X$. 

The hyperbolic and spherical versions of Ptolemy's inequality were studied by Haantjes \cite{H} and Valentine \cite{ValH,ValS}. For higher dimensions see Andalafte and Valentine \cite{AV}. By the four-point comparison property, every $\CAT(-c^2)$ space satisfies \eqref{PT condition} \cite[Proposition~3.1]{MSH}. For $\kappa>0$, every quadrilateral of perimeter less than $2\pi/\sqrt{\kappa}$ in a $\CAT(\kappa)$ space satisfies \eqref{Ptolemy inequality} with each distance $r$ replaced by $\sin(\sqrt{\kappa}\,r/2)$ \cite{GM}. See also \cite{SchotzT} for related sharp inequalities under positive upper curvature bounds.

For a $\CAT(-1)$ space, there are two forms of the Ptolemy inequality. Its metric satisfies \eqref{PT condition} with $c=1$, while Bourdon metrics on its boundary at infinity satisfy \eqref{Ptolemy inequality} \cite{FSboundary,NS}.

For $\kappa<0$, Berg and Nikolaev \cite{BN18} obtained a four-point characterization of $\CAT(\kappa)$ spaces in terms of the $\kappa$-quadrilateral cosine. In the case of \eqref{PT condition}, Miao and Schroeder \cite[Remark~3.2]{MSH} asked whether every geodesic $\PT_\kappa$-space is $\CAT(\kappa)$ for $\kappa<0$. Miao \cite[Chapter~7]{Miao} subsequently studied this question under the additional assumption of $\kappa$-Busemann convexity. Our first main result gives an affirmative answer without any additional convexity assumption.

\begin{theorem}\label{negative theorem}
Let $\kappa<0$. A geodesic metric space $(X,\d)$ is $\CAT(\kappa)$ if and only if it is a $\PT_\kappa$-space. More generally, if $X$ has approximate midpoints, then $X$ is a $\PT_\kappa$-space if and only if its metric completion is $\CAT(\kappa)$.
\end{theorem}

Here and below, for $a,b\in X$ and $\eps\geq0$, we write
\begin{equation}\label{eq:lens}
 L_\eps(a,b):=\overline B\left(a,\frac{\d(a,b)}2+\eps\right)\cap\overline B\left(b,\frac{\d(a,b)}2+\eps\right).
\end{equation}
We say that $X$ has \emph{approximate midpoints} if $L_\eps(a,b)\ne\varnothing$ for all $a,b\in X$ and $\eps>0$. In particular, Theorem~\ref{negative theorem} applies to length spaces.

To see why the sign of $\kappa$ matters, let $\kappa=-c^2<0$ and
fix $a\ne b$. For any $x,y\in L_\eps(a,b)$ in a
$\PT_{-c^2}$-space with approximate midpoints, for any $\eps>0$, we will show the following:
\begin{equation}\label{eq:introlens}
 \cosh\!\left(\frac{c\,\d(x,y)}4\right)
 \leq\frac{s_c(\d(a,b)/2+\eps)}{s_c(\d(a,b)/2)}.
\end{equation}
Letting $\eps\downarrow0$, we obtain $ \lim_{\eps\downarrow0}\diam L_\eps(a,b)=0.$ Thus, for $\kappa<0$,  \eqref{PT condition} automatically implies the stability of approximate midpoints. However, when $\kappa=0$ , the above estimate does not give information on $\d(x,y)$.

\medskip
\noindent\textbf{Zero curvature.}
Foertsch, Lytchak and Schroeder \cite[Theorems~1.2, 1.3 and Remark~4.1]{FLS} proved that every locally compact geodesic Ptolemy space is uniquely geodesic and that a geodesic Ptolemy space is $\CAT(0)$ if and only if it is Busemann convex. In fact, \eqref{Ptolemy inequality} implies convexity of the distance to each fixed point. The difficulty is to prove that $t\mapsto \d(\gamma_t,\eta_t)$ is convex for any two constant-speed geodesics $\gamma,\eta$.

A natural question, attributed to Foertsch, Lytchak and Schroeder in \cite{EN,ENU}, is whether every proper geodesic Ptolemy space is $\CAT(0)$. This question was explicitly formulated by Foertsch and Schroeder \cite[Section~1.2]{FS} and later restated by Miao and Schroeder \cite[Question~Q]{MS}.

Our next result gives an affirmative answer to this question. More generally, we characterize $\CAT(0)$ spaces among geodesic Ptolemy spaces in terms of the stability of approximate midpoints, motivated by \eqref{eq:introlens}.

\begin{theorem}\label{zero theorem}
Every locally compact geodesic Ptolemy space is $\CAT(0)$. More generally, for a geodesic Ptolemy space $(X,\d)$, the following statements are equivalent.
\begin{enumerate}
\item $X$ is $\CAT(0)$.
\item For every $a,b\in X$,
\begin{equation}\label{stability condition}
 \lim_{\eps\downarrow0}\diam L_\eps(a,b)=0.
\end{equation}
\item Every point of $X$ has a neighborhood $U$ such that \eqref{stability condition} holds for a dense subset of $U\times U$.
\end{enumerate}
\end{theorem}

We say that a pair $(a,b)$ is \emph{stable} if it satisfies \eqref{stability condition}. Notice that in \eqref{stability condition} the endpoints $a,b$ are fixed and no rate of convergence is required. Once we obtain $\CAT(0)$ comparison, the Bruhat--Tits CN inequality \cite{BT} gives
\begin{equation}\label{sharp diam inequality}
 \diam L_\eps(a,b)\leq 2\sqrt{\d(a,b)\eps+\eps^2}
\end{equation}
for all $a,b\in X$ and $\eps>0$, with equality in the Euclidean plane.

The relation between \eqref{Ptolemy inequality} and nonpositive curvature has been studied in several settings. Schoenberg \cite{Schoenberg} proved that a normed space is Ptolemaic if and only if its norm is induced by an inner product. Kay \cite{Kay63,Kay} studied the local Ptolemy inequality in Riemannian manifolds and Hilbert geometries. Buckley, Falk and Wraith \cite{BFW} proved the global characterization for complete Riemannian manifolds and showed that a Ptolemaic Finsler manifold is Riemannian. For a similar result on metric simplicial complexes, see Buckley, Wraith and McDougall \cite{BWM}.

For a Lorentzian analogue, see the work of Rott, Zanardini and the author \cite{RXZ}, where the reversed Ptolemy inequality for causally ordered points is shown to be equivalent to global timelike triangle comparison with the Minkowski plane in globally hyperbolic spacetimes.

For proper geodesic Ptolemy spaces, Foertsch and Schroeder \cite{FS} proved strict distance convexity. Miao and Schroeder \cite{MS} established a flat strip theorem and asked in Remark 2.6 whether nearest-point projections onto nonempty closed convex sets are nonexpansive. This follows from Theorem \ref{zero theorem} and \cite[Proposition II.2.4]{BH}. We also obtain a local version of Theorem \ref{zero theorem} related to a question of Kay \cite{Kay} and answer the invariant flat question at the end of \cite{FS} (see Corollaries \ref{cor:kay} and \ref{cor:flat}).

The $\CAT(0)$ condition also admits several characterizations in terms of four-point inequalities. In particular, every $\CAT(0)$ space satisfies the following special case of the Gromov--Sturm four-point inequalities \cite{Gromov,Sturm},
\begin{equation}\label{eq:weighted}
 \frac{1-t}{2}\bigl(\d^2(p,a)+\d^2(p,b)\bigr)
 +\frac{t}{2}\bigl(\d^2(q,a)+\d^2(q,b)\bigr)
 \geq \frac{\d^2(a,b)}4+t(1-t)\d^2(p,q)
\end{equation}
for all $a,b,p,q\in X$ and $t\in(0,1)$. For $t=1/2$, this reduces to the quadrilateral inequality, which was shown by Berg and Nikolaev \cite{BN07,BN} to characterize $\CAT(0)$ spaces among geodesic spaces (see also \cite{Sato}). They also obtained a characterization in terms of a metric version of the Cauchy--Schwarz inequality. More recently, Lebedeva, Petrunin and Zolotov \cite[Proposition~1.3(ii)]{LPZ} proved that a geodesic space is $\CAT(0)$ if  \eqref{eq:weighted} holds for a single fixed $t\in(0,1)$ and all quadruples of points. 

\medskip
\noindent\textbf{Finite dimension.}
Can the four-point example at the beginning of this section be realized in a finite-dimensional complete geodesic Ptolemy space? Our third result shows that this is impossible. Here and below, $\dim$ denotes covering dimension (see \cite[Definition~1.6.7]{Eng}).

\begin{theorem}\label{thm:dim}
Every complete finite-dimensional geodesic Ptolemy space is $\CAT(0)$. More generally, it suffices that every compact subset be finite dimensional.

If a complete geodesic Ptolemy space $X$ fails to be $\CAT(0)$, there exists $o\in X$ such that every ultratangent at $o$ has nonunique geodesics and every neighborhood of $o$ contains an infinite-dimensional compact subset.
\end{theorem}

Notice that no uniform bound on the dimensions of compact subsets is required. Moreover, this condition is independent of local compactness.

An \emph{ultratangent} of $X$ at $o$ is a pointed metric ultralimit of $(X,\rho_j^{-1}\d,o)$ with $\rho_j\downarrow0$ (see also \cite[Section 6H]{AKP}). In particular, a complete geodesic Ptolemy space is $\CAT(0)$ if and only if every point admits at least one uniquely geodesic ultratangent (see Theorem \ref{thm:tangent}).

\medskip
\medskip
\noindent\textbf{Idea of the proofs.}
We first prove Theorem~\ref{zero theorem}. Let $(X,\d)$ be a geodesic Ptolemy space. Fix a stable pair $(a,b)$ and let $m$ be its midpoint. By \eqref{stability condition}, every minimizing sequence for the function
\[
 J_{a,b}(p):=\frac{\d^2(p,a)+\d^2(p,b)}2
\]
converges to $m$. A key observation of this paper is that this qualitative information for a single pair yields a uniform quadratic growth estimate. In Section~\ref{sec:variance}, we prove that
\begin{equation}\label{eq:V}
 J_{a,b}(p)\geq\frac{\d^2(a,b)}4+\mu\d^2(p,m)
 \qquad\text{for all }p\in X,
\end{equation}
for $\mu=1/1025$, which is independent of $a,b$ and $X$.  This is precisely \eqref{eq:weighted} with $q=m$ and $t=\mu$. To prove \eqref{eq:V}, we move $p$ slightly towards each endpoint and take a weighted average of the resulting estimates to cancel the linear terms.

In Section~\ref{sec:transfer}, we pass from \eqref{eq:V} to the strong convexity of the squared distance. Let $\lambda$ be the optimal constant in
\begin{equation}\label{eq:C}
 J_{a,b}(p)\geq\lambda\frac{\d^2(a,b)}4+\d^2(p,m)
\end{equation}
for all $a,b,p\in X$ and all midpoints $m$ of $a$ and $b$, and let $K$ be the optimal constant in the metric version of the Cauchy--Schwarz inequality. Under condition \textup{(iii)} of Theorem~\ref{zero theorem}, \eqref{eq:V} extends by approximation to all sufficiently close pairs locally. Perturbing both endpoints of a short geodesic segment towards $p$, we obtain
\[
 \lambda\geq\frac{2}{\mu^{-1}+K}>0.
\]
Since \eqref{eq:C} in turn implies \eqref{eq:V} with $\mu=\lambda$, repeating the argument gives $\lambda K\geq1$. On the other hand, a comparison on two concentric spheres yields
\[
 K\leq\frac{3-\lambda}{1+\lambda}.
\]
Combining the two estimates yields $\lambda=K=1$, which gives $\CAT(0)$ comparison.

For Theorem~\ref{negative theorem}, we first establish in Section~\ref{sec:change} that $ \PT_{-c^2}\Longrightarrow\PT_0.$ Together with \eqref{eq:introlens}, Theorem~\ref{zero theorem} then gives $\CAT(0)$ comparison, passing to the completion if necessary. To recover the curvature bound $-c^2$, we deduce from \eqref{PT condition} that
\[
 \big|\partial_s\partial_t
 \log s_c(\d(\alpha_s,\beta_t))\big|
 \leq \frac{1}{s_c^2(\d(\alpha_s,\beta_t))}
\]
in the sense of distributions for any two unit-speed geodesics $\alpha,\beta$ with disjoint images. Combining this estimate with the comparison on concentric spheres, we obtain triangle comparison in hyperbolic polar coordinates.

Finally, suppose that $X$ is complete and fails to be $\CAT(0)$. Starting with an unstable pair, we construct in Section~\ref{sec:consequences} a sequence of pairs converging to a common point $o$, with the relative separation of their approximate midpoints bounded away from zero at all small scales. Thus every ultratangent at $o$ contains a pair with distinct midpoints. From such a pair we construct, for each $k\geq1$, a continuous map $ f_k:[-1,1]^k\longrightarrow\overline B(o,2^{-k})$ taking opposite faces to disjoint sets. Hence $\dim f_k([-1,1]^k)\geq k$, and every neighborhood of $o$ contains an infinite-dimensional compact subset. \section{Quadratic growth and separation of midpoints}\label{sec:variance}

In this section, $(X,\d)$ is a geodesic Ptolemy space. We denote by $[a,b]$ the image of any fixed geodesic from $a$ to $b$. We say a geodesic $\gamma:[0,1]\to X$ is constant-speed  if 
\[
\d(\gamma_s,\gamma_t)=|s-t|\d(\gamma_0,\gamma_1)\quad \text{for all }s, t\in [0,1].
\] 
If $X$ consists of a single point, Theorem~\ref{zero theorem} is immediate. We therefore assume that $X$ has at least two points. From the Ptolemy inequality \eqref{Ptolemy inequality}, we first introduce the following lemma.
\begin{lemma}[\cite{MS}, Lemma~2.1]\label{Convexity}
    For every $p\in X$ and every constant-speed geodesic $\gamma:[0,1]\to X$, we have 
\begin{equation}\label{eq:conv}
    \d(p,\gamma_t)\leq (1-t)\d(p,\gamma_0)+t\d(p,\gamma_1),\quad t\in [0,1]
\end{equation}
\end{lemma}
In particular, balls and the sets $L_\eps(a,b)$ in \eqref{eq:lens} are convex. For $a,b,z\in X$, set
\[
 W(a,b):=\lim_{\eps\downarrow0}\diam L_\eps(a,b),\qquad
 W_z(a,b):=\lim_{\eps\downarrow0}\sup_{x\in L_\eps(a,b)}\d(z,x).
\]
By the monotonicity, both limits exist. For $x,y\in L_\eps(a,b)$, from \eqref{Ptolemy inequality}, we obtain $\d(a,b)\d(x,y)\leq2(\d(a,b)/2+\eps)^2$. Consequently,
\begin{equation}\label{eq:widthhalf}
 0\leq W(a,b)\leq \d(a,b)/2 .
\end{equation}

\subsection{Quadratic growth at a midpoint}

\begin{proposition}\label{prop:variance}
If $(a,b)$ is stable, then $a,b$ have a unique midpoint $m$ and
\begin{equation}\label{eq:growth}
 \frac{\d^2(p,a)+\d^2(p,b)}{2}\geq \frac{\d^2(a,b)}{4}+\frac1{1025}\d^2(p,m),\qquad p\in X.
\end{equation}
The same conclusion holds if $(a,b)$ is the limit of a sequence of stable pairs. Moreover, for every pair with $\d(a,b)=2$, we have
\begin{equation}\label{eq:width}
 0\leq\diam L_\eps(a,b)-W(a,b)\leq100\eps^{1/3},
 \qquad 0<\eps\leq1/2 .
\end{equation}
\end{proposition}

\begin{proof}
We may assume $a\ne b$ and rescale the metric so that $\d(a,b)=2$. Fix $z\in L_{1/2}(a,b)$. For $p\in X$, write
\[
 u:=\d(a,p),\quad v:=\d(b,p),\quad r:=\d(z,p),\quad w:=\tfrac12(u-v),\quad E:=u+v-2.
\]
By the triangle inequality, $E\geq0$. Moreover,
\[
 J_{a,b}(p)-1=w^2+E+\tfrac14 E^2\qquad \text{where } J_{a,b}(p):=\frac{u^2+v^2}2.
\]
We first estimate $r$ in terms of $w$ and $E$. Set $\Omega:=\{p\in X:E(p)\leq1\}.$ We claim that for every $p\in\Omega$ and $0<\eta\leq1$,
\begin{equation}\label{eq:barrier}
 r\leq |w|+(1+\eta)
 \left(W_z(a,b)+16\sqrt{E/\eta}\right).
\end{equation}

\smallskip\noindent
\textbf{Step 1. } Fix $\eta\in(0,1]$. We define a function $B:\Omega\to[0,\infty)$ as follows. For $p\in\Omega$ with $r(p)>|w(p)|$, let $B(p)$ be the unique positive solution of
\[
 r(p)=B(p)+\sqrt{w(p)^2+\eta^2B(p)^2}.
\]
Otherwise, set $B(p)=0$. For simplicity, we omit the dependence on $p$ whenever there is no ambiguity. Then $B$ is continuous, $ B\leq(r-|w|)_+ $ and $r\leq |w|+(1+\eta)B.$ Set
\[
 L:=\frac{16}{\sqrt\eta},\qquad \Psi:=B-L\sqrt E.
\]
To prove \eqref{eq:barrier}, it suffices to show that $ \sup_\Omega\Psi\leq W_z(a,b).$

Suppose, to the contrary, that $ S:=\sup_\Omega\Psi>W_z(a,b).$ Since $u+v\leq3$ and
\[
 \Psi\leq B\leq r\leq\frac32+\min\{u,v\}\leq3,
\]
we know $S<\infty$. Choose a maximizing sequence $(p_n)\subset\Omega$ such that $\Psi(p_n)\to S$.

We first show that $E(p_n)$ is bounded away from zero for all sufficiently large $n$. By the definition of $W_z(a,b)$, there exists $\delta>0$ such that $\sup_{x\in L_\delta(a,b)}\d(z,x)<S.$ Let $p\in\Omega$ satisfy $E(p)\leq2\delta$. If $w\geq0$, take $q\in[p,a]$ with $\d(p,q)=w$. Then
\[
 \d(a,q)=u-w=1+\frac E2,\qquad \d(b,q)\leq v+w=1+\frac E2.
\]
If $w<0$, we interchange $a$ and $b$. In either case, $\d(p,q)=|w|$ and $q\in L_{E/2}(a,b)\subset L_\delta(a,b)$. Hence
\[
 \Psi(p)\leq B(p)\leq(r-|w|)_+\leq\d(z,q)\leq\sup_{x\in L_\delta(a,b)}\d(z,x)<S.
\]
Since $\Psi(p_n)\to S>0$, after discarding finitely many terms, we have
\[
 E(p_n)>2\delta,\qquad r(p_n)\geq B(p_n)\geq\Psi(p_n)>\frac S2.
\]

\smallskip\noindent
\textbf{Step 2.}
Set $e_n:=S-\Psi(p_n)$. Then $e_n\geq0$ and tends to 0. In Steps 2 and 3, we write $p=p_n$ and suppress the index $n$ except in $e_n$. The following estimates hold for each sufficiently large $n$. Define
\[
 M:=\frac{L}{\sqrt E},\qquad t:=\frac{2r}{M}.
\]
Since $M\geq16$ and $0<r\leq3$, we have $0<t\leq3/8$. Choose $p_a\in[p,a]$ and $p_b\in[p,b]$ such that $\d(p,p_a)=tu$ and $\d(p,p_b)=tv$. By convexity of $E$ and the fact that $E(a)=E(b)=0$, we have $E(p_i)\leq(1-t)E$ for $i\in\{a,b\}$. In particular, $p_i\in\Omega$.

For $i\in\{a,b\}$ and $h\in\{u,v,r,w,E,B\}$, write $h_i:=h(p_i)$. Set
\[
 \Delta_i:=E-E_i,\qquad \xi_a:=-tu,\qquad \xi_b:=tv.
\]
For any pair $h=(h_a,h_b)\in\mathbb R^2$, define its weighted average by
\[
 \avg{h}:=\frac{vh_a+uh_b}{u+v}.
\]
It follows that
\begin{equation}\label{eq:shift}
 tE\leq\Delta_i\leq E,\qquad \avg{\xi}=0,\qquad \avg{\xi^2}=t^2uv.
\end{equation}
Since $u_a=(1-t)u$ and $v_b=(1-t)v$, we obtain
\begin{equation}\label{Identities of uv}
 v_a=v+tu-\Delta_a,\qquad u_b=u+tv-\Delta_b.
\end{equation}
The triangle inequality and the Ptolemy inequality give, respectively,
\[
 \begin{aligned}
 \d(p_a,p_b)&\geq\max\{u_b-u_a,v_a-v_b\}=t(u+v)-\min\{\Delta_a,\Delta_b\},\\ r\,\d(p_a,p_b)&\leq tu r_b+tv r_a=t(u+v)\avg{r}.
 \end{aligned}
\]
Since $\min\{\Delta_a,\Delta_b\}\leq\avg{\Delta}$, $u+v\geq2$ and $t=2r/M$, we conclude that
\begin{equation}\label{eq:lower}
 \avg{r}\geq r-\frac{r\avg{\Delta}}{t(u+v)} \geq r-\frac M4\avg{\Delta}.
\end{equation}

\smallskip\noindent
\textbf{Step 3.} Since $\Psi(p_i)\leq S=\Psi(p)+e_n$, we have
\[
 \begin{aligned}
 B-B_i\geq L\bigl(\sqrt E-\sqrt{E_i}\bigr)-e_n =\frac{L\Delta_i}{\sqrt E+\sqrt{E_i}}-e_n\geq\frac M2\Delta_i-e_n \geq rE-e_n,
 \end{aligned}
\]
where the last inequality follows from $\Delta_i\geq tE$. By Step~1, $rE>S\delta$. Since $e_n\to0$, we have $B_i\leq B$ for $i\in\{a,b\}$ and all sufficiently large $n$. By \eqref{Identities of uv},
\[
 w_a=w+\xi_a+\frac{\Delta_a}{2},\qquad
 w_b=w+\xi_b-\frac{\Delta_b}{2}.
\]
By the definition of $B_i$, the inequality $B_i\leq B$ and the $1$-Lipschitz continuity of $s\mapsto\sqrt{s^2+\eta^2B^2}$, we have
\[
 r_i\leq B_i+\sqrt{w_i^2+\eta^2B_i^2}
 \leq B_i+\sqrt{(w+\xi_i)^2+\eta^2B^2}+\frac{\Delta_i}{2}.
\]
 As $B>0$, we have
\[
 r-B=\sqrt{w^2+\eta^2B^2}\geq\eta B,\qquad
 r-B\geq\frac{\eta r}{1+\eta}\geq\frac{\eta r}{2}.
\]
We now take the weighted average of the estimates for $r_a$ and $r_b$. Since $\avg{(w+\xi)^2}=w^2+t^2uv$ by \eqref{eq:shift}, the concavity of the square root yields
\[
 \begin{aligned}
 \avg{r}&\leq\avg{B}+\frac12\avg{\Delta}+\sqrt{\avg{(w+\xi)^2}+\eta^2B^2}\\
 &\leq B-\frac{M-1}{2}\avg{\Delta}+e_n+\sqrt{(r-B)^2+t^2uv}\\
 &\leq r-\frac{M-1}{2}\avg{\Delta}+\frac{t^2uv}{\eta r}+e_n.
 \end{aligned}
\]
The last inequality comes from $\sqrt{x^2+y}\leq x+y/(2x)$ for $x>0$ and $y\geq0$. Combining with \eqref{eq:lower} and using $\avg{\Delta}\geq tE$, we obtain
\[
 \left(\frac M4-\frac12\right)tE \leq\left(\frac M4-\frac12\right)\avg{\Delta} \leq\frac{t^2uv}{\eta r}+e_n.
\]
After division by $MtE=2rE$, we deduce from $M\geq16$, $\eta M^2E=\eta L^2=256$ and $uv\leq9/4$ that
\[
 \frac7{32}\leq\frac14-\frac1{2M}\leq\frac{2uv}{\eta L^2}+\frac{e_n}{2rE}\leq\frac9{512}+\frac{e_n}{2rE}.
\]
By Step~1, $r(p_n)E(p_n)>S\delta$. Hence
\[
 0\leq\frac{e_n}{2r(p_n)E(p_n)} \leq\frac{S-\Psi(p_n)}{2S\delta}\longrightarrow0\qquad\text{as }n\to\infty.
\]
Letting $n\to\infty$ yields $7/32\leq9/512$, a contradiction, which proves \eqref{eq:barrier}.

\smallskip\noindent
\textbf{Step 4.} Suppose $(a,b)$ is stable. Then $L_0(a,b)=\{m\}$ and $W_m(a,b)=0$. Taking $z=m$ and $\eta=1$ in \eqref{eq:barrier}, for $E\leq1$ we get
\[
 r^2\leq(|w|+32\sqrt E)^2\leq1025(w^2+E)\leq1025\big(J_{a,b}(p)-1\big).
\]
If $E\geq1$, set $s=(u+v)/2\geq3/2$. By \eqref{eq:conv}, $r\leq s$ and $J_{a,b}(p)-1\geq s^2-1\geq5r^2/9$. The estimate \eqref{eq:growth} follows by homogeneity.

If stable pairs $(a_n,b_n)$ with midpoints $m_n$ converge to $(a,b)$, then for any midpoint $m$ of $a,b$,
\[
 \frac{\d^2(m_n,m)}{1025} \leq J_{a_n,b_n}(m)-\frac{\d^2(a_n,b_n)}{4}\longrightarrow0 .
\]
Thus $m$ is unique and \eqref{eq:growth} follows by passing to the limit at an arbitrary $p\in X$.

\smallskip\noindent
\textbf{Step 5.} For $\d(a,b)=2$ and $p\in L_\eps(a,b)$,
$0<\eps\leq1/2$, we have $|w|\leq\eps$ and $E\leq2\eps$. Since $W_z(a,b)\leq3$, the choice $\eta=\eps^{1/3}$ in \eqref{eq:barrier} yields
\begin{equation}\label{eq:pole}
 \d(z,p)\leq W_z(a,b)+50\eps^{1/3},\qquad z\in L_{1/2}(a,b).
\end{equation}
Now fix $z\in L_\eps(a,b)$ and let $q\in L_\delta(a,b)$ with $0<\delta<\eps$. Since $q\in L_\delta(a,b)\subset L_{1/2}(a,b)$, we may apply \eqref{eq:pole} with $q$ as the fixed point and $z$ in place of $p$, which gives
\[
 \d(q,z)\leq W_q(a,b)+50\eps^{1/3}
 \leq\diam L_\delta(a,b)+50\eps^{1/3}.
\]
We now take the supremum over $q\in L_\delta(a,b)$ and let $\delta\downarrow0$ to deduce that $W_z(a,b)\leq W(a,b)+50\eps^{1/3}.$ Consequently,
\[
 W(a,b)\leq\diam L_\eps(a,b)=\sup_{z,p\in L_\eps(a,b)}\d(z,p)\leq W(a,b)+100\eps^{1/3},
\]
where the first inequality follows from the monotonicity of $\delta\mapsto\diam L_\delta(a,b)$, which proves \eqref{eq:width}.
\end{proof}

Let $\omega$ be a nonprincipal ultrafilter on $\mathbb N$. We refer to \cite[Section~I.5]{BH} for the definition of metric ultralimits. As a consequence of \eqref{eq:width}, the quantity $W$ commutes with ultralimits.

\begin{lemma}\label{lem:ultrawidth}
Let $(X_n,\d_n,o_n)$ be pointed geodesic Ptolemy spaces and let $Y:=\lim_\omega(X_n,\d_n,o_n)$. Let $a,b\in Y$ be represented by the sequences $(a_n)$ and $(b_n)$, respectively. Then
\[
 \diam L_0^Y(a,b)=W_Y(a,b)=\lim_\omega W_{X_n}(a_n,b_n).
\]
Moreover, the diameter of $L_0^Y(a,b)$ is attained.
\end{lemma}

\begin{proof}
Denote $h_n:=\d_n(a_n,b_n)/2$, $h:=\lim_\omega h_n$ and $L:=\lim_\omega W_{X_n}(a_n,b_n)$. By \eqref{eq:widthhalf}, $0\leq L\leq h$. If $h=0$, then $a=b$ and both sides vanish. We may therefore assume that $h>0$.

Choose $u_n,v_n\in L_{1/n}^{X_n}(a_n,b_n)$ such that $\d_n(u_n,v_n)\geq W_{X_n}(a_n,b_n)-1/n.$ Then $(u_n)$ and $(v_n)$ represent midpoints $u$ and $v$ of $a$ and $b$, respectively, and
\[
 L\leq\diam L_0^Y(a,b)\leq W_Y(a,b).
\]

Conversely, fix $0<\delta<h/4$ and let $u,v\in L_\delta^Y(a,b)$. Choose representatives $(u_n)$ and $(v_n)$ of $u$ and $v$, respectively. For $\omega$-a.e. $n$, $u_n,v_n\in L_{2\delta}^{X_n}(a_n,b_n)$ and $4\delta<h_n$. Applying \eqref{eq:width} to the rescaled metric $\d_n/h_n$, we obtain
\[
 \d_Y(u,v)\leq L+100h^{2/3}(2\delta)^{1/3}.
\]
We take the supremum over $u,v\in L_\delta^Y(a,b)$ and then let $\delta\downarrow0$. This yields $W_Y(a,b)\leq L$ and completes the proof.
\end{proof}

\subsection{Separation of approximate midpoints}\label{sec:obstruction}

In this subsection, we investigate how the instability of a pair is inherited by its approximate midpoints. We begin with exact midpoints and give a quantitative version of the uniqueness argument of Foertsch, Lytchak and Schroeder \cite[Section~4]{FLS}.

\begin{lemma}\label{lem:separation}
Let $\d(a,b)=2h>0$ and let $x,y$ be distinct midpoints of $a,b$. Denote $C:=\d(x,y)$. For $0<s<h$ take $x_s\in[x,b]$ with $\d(x,x_s)=s$ and let $z_s$ be any midpoint of $x_s,y$. Then for every midpoint $z$ of $x,y$,
\begin{equation}\label{eq:sep}
 \liminf_{s\downarrow0}\d(z,z_s)\geq\frac{C^2}{2h}.
\end{equation}
In particular, $(x,y)$ is unstable.
\end{lemma}
\begin{proof}
Rescale so that $h=1$. By \eqref{eq:conv} and the triangle inequality,
\[
 \d(a,z)=\d(b,z)=1,\qquad \d(a,z_s)=1+s/2,\qquad \d(b,z_s)=1-s/2.
\]
Indeed, the sum of the two distances is at least $2$ and the upper bounds given by \eqref{eq:conv} add up to $2$. Write $C_s:=\d(x_s,y)=C+\xi$, where $|\xi|\leq s$ by the triangle inequality. By \eqref{Ptolemy inequality},
\[
 \begin{aligned}
 C(1+s/2)&=\d(x,y)\d(a,z_s)\leq C_s/2+\d(x,z_s),\\ C_s&=\d(x_s,y)\d(b,z)\leq (1-s)C/2+\d(x_s,z).
 \end{aligned}
\]
It follows that
\[
 \d(x,z_s)\geq C(1+s/2)-C_s/2,\qquad \d(x_s,z)\geq C_s-(1-s)C/2.
\]
Both lower bounds tend to $C/2>0$ as $s\downarrow0$. A further application of \eqref{Ptolemy inequality} gives, for all sufficiently small $s>0$,
\begin{equation}\label{eq:prodsep}
 \begin{aligned}
 s\,\d(z,z_s)\geq \d(x,z_s)\d(x_s,z)-\frac{CC_s}{4}\geq \frac{C^2s}{2}+\frac{C^2s^2}{4}+\frac{Cs\xi}{4}-\frac{\xi^2}{2}.
 \end{aligned}
\end{equation}
Since $|\xi|\leq s$, we deduce that
\[
 \d(z,z_s)\geq
 \frac{C^2}{2}-\left(\frac C4+\frac12\right)s.
\]
We let $s\downarrow0$ and obtain \eqref{eq:sep}
by homogeneity.

Finally, observe that
\[
 \max\{\d(x,z_s),\d(y,z_s)\}\leq s+\frac{C_s}{2} \leq\frac C2+\frac{3s}{2}.
\]
Thus $z,z_s\in L_{3s/2}(x,y)$, and hence
\[
 W(x,y)\geq \liminf_{s\downarrow0}\d(z,z_s)\geq\frac{C^2}{2h}>0.
\]
Consequently, $(x,y)$ is unstable by \eqref{stability condition}.
\end{proof}

\begin{proposition}\label{prop:propagation}
Let $\d(a,b)=2h>0$, $\eps_n\downarrow0$ and $x_n,y_n\in L_{\eps_n}(a,b)$.
If $\d(x_n,y_n)\to C>0$, then
\begin{equation}\label{eq:propagation}
 \liminf_{n\to\infty}W(x_n,y_n)\geq\frac{C^2}{2h}.
\end{equation}
\end{proposition}
\begin{proof}
Passing to a subsequence, we may assume that $W(x_n,y_n)$ converges to its lower limit $L$.

Consider the metric ultrapower $Y=X^\omega$. Then $x=[x_n]$ and $y=[y_n]$ are midpoints of $a,b$ in $Y$ with $\d_Y(x,y)=C$. By Lemmas~\ref{lem:separation} and~\ref{lem:ultrawidth},
\[
 L=W_Y(x,y)\geq\frac{C^2}{2h}.\qedhere
\]
\end{proof}

\section{From quadratic growth to CAT(0) comparison}\label{sec:transfer}

Throughout this section, $(X,\d)$ is a geodesic Ptolemy space containing at least two points. Let $\lambda$ be the supremum of all constants $\beta$ such that
\begin{equation}\label{eq:strong}
 \d^2(p,\gamma_t)\leq(1-t)\d^2(p,\gamma_0)+t \d^2(p,\gamma_1)-\beta t(1-t)\d^2(\gamma_0,\gamma_1)
\end{equation}
for every $p\in X$, every constant-speed geodesic $\gamma:[0,1]\to X$ and every $t\in[0,1]$.  By Lemma~\ref{Convexity} and the convexity of the square on $[0,\infty)$, the coefficient $\beta=0$ is admissible. Taking $p=\gamma_0\ne\gamma_1$ and $t\in(0,1)$ in \eqref{eq:strong} gives $\beta\leq1$. Moreover, we can see that the supremum is also admissible by passing to the limit. So, $0\leq \lambda\leq 1$. Equivalently, $\lambda$ is the
optimal constant in \eqref{eq:C}. Indeed, along a unit-speed geodesic
$\eta$, \eqref{eq:C} means that $s\mapsto \d^2(p,\eta_s)-\lambda s^2$
is midpoint convex, hence convex by continuity.

Set $F(a,x):=\d^2(a,x)/2$ and
\begin{equation}\label{eq:K}
 K:=\sup_{a\ne b,\,x\ne y}
 \frac{|F(a,x)-F(a,y)-F(b,x)+F(b,y)|}{\d(a,b)\d(x,y)} .
\end{equation}
Thus $K$ is the optimal constant in the metric Cauchy--Schwarz inequality of Berg and Nikolaev \cite{BN}.  We first observe that $1\leq K\leq3$. The lower bound follows by taking $x=a$ and $y=b$. For the upper bound, let
\[
(u,v,w,z):=\big(\d(a,x),\d(a,y),\d(b,x),\d(b,y)\big).
\]
By the Ptolemy inequality and the triangle inequality,
\[
 \begin{aligned}
 \tfrac12|u^2-v^2-w^2+z^2|
 &=\big|uz-vw+\tfrac12(u-v+w-z)(u+v-w-z)\big|\\
 &\leq \d(a,b)\d(x,y)+\tfrac12\cdot 2\d(x,y)\cdot 2\d(a,b).
 \end{aligned}
\]
Both $\lambda$ and $K$ are invariant under rescaling of the metric.

\subsection{Perturbation of the endpoints}

The following lemma allows us to use \eqref{eq:V} with the error term depending only on the displacement of one endpoint.

\begin{lemma}\label{lem:one}
Let $\d(a,b)=2h>0$ and let $m$ be a midpoint of $a,b$. Suppose that \eqref{eq:V} holds for $a,b,m$ and all $p\in X$ with $0<\mu\leq1$. If $z\in X$ satisfies $D:=\d(b,z)>\sqrt2\,h$, then
\begin{equation}\label{eq:one}
 2\d^2(m,z)\leq D^2-2h^2+\mu^{-1}\d^2(a,z) .
\end{equation}
\end{lemma}
\begin{proof}
For $q\in[b,z)$, denote $s:=\d(b,q)<D$ and $H:=\d(m,q)$. Applying \eqref{eq:V} to $a,b,q$ and the Ptolemy inequality to $m,z,a,q$, we obtain
\[
 \d^2(a,q)\geq2h^2-s^2+2\mu H^2,\qquad
 \d(m,z)\d(a,q)\leq h(D-s)+\d(a,z)H.
\]
If $0<s<\sqrt2\,h$, the first lower bound is positive. It follows from the Cauchy--Schwarz inequality that
\[
 \d^2(m,z)\leq
 \frac{[h(D-s)+\d(a,z)H]^2}{2h^2-s^2+2\mu H^2}
 \leq\frac{h^2(D-s)^2}{2h^2-s^2}+\frac{\d^2(a,z)}{2\mu}.
\]
Choosing $s=2h^2/D<\min\{D,\sqrt2\,h\}$, which minimizes the first term on the right-hand side, we obtain
\[
\d^2(m,z)\leq\frac{D^2}{2}-h^2+\frac{\d^2(a,z)}{2\mu}.
\]
The desired estimate follows.
\end{proof}

\begin{proposition}\label{prop:transfer}
Suppose that for some $\mu\in(0,1]$ every point has a neighborhood $U$ such that \eqref{eq:V} holds for all $a,b\in U$, all their midpoints and all $p\in X$. Then
\begin{equation}\label{eq:transfer}
 \lambda\geq\frac{2}{\mu^{-1}+K}.
\end{equation}
\end{proposition}
\begin{proof}
 Denote $B:=\mu^{-1}+K$. Since $\mu\leq1$ and
$K\geq1$, we have $B\geq2$.  We prove \eqref{eq:transfer} by contradiction.  Suppose that $\lambda<2/B$ and choose $\beta \in (\lambda,2/B).$

\smallskip\noindent
\textbf{Step 1.} Since $\beta>\lambda$, the inequality \eqref{eq:strong} fails with the parameter $\beta$. Hence, there exist $p\in X$,  a unit-speed geodesic $\gamma:[s_1,s_2]\to X$  and some $s_0\in(s_1,s_2)$ such that
\begin{equation}\label{concave inequality}
f(s_0)>\frac{s_2-s_0}{s_2-s_1}f(s_1)+\frac{s_0-s_1}{s_2-s_1}f(s_2)
\end{equation}
where $f(s):=\d(p,\gamma_s)^2-\beta s^2.$  Let $\ell$ be the affine interpolant of $f$ at $s_1$ and $s_2$. By \eqref{concave inequality}, there exists $\sigma\in(s_1,s_2)$ such that
\[
(f-\ell)(\sigma)=\max_{s\in[s_1,s_2]}(f-\ell)(s)>0.
\]
Moreover, $p\notin\gamma([s_1,s_2])$. Indeed, otherwise $f(s)=(s-s_*)^2-\beta s^2$ for some $s_*\in[s_1,s_2]$, which is convex since $\beta\leq1$, contradicting
\eqref{concave inequality}.

Writing $R:=\d(p,\gamma_\sigma)>0$ and replacing $\d$ and $\gamma_s$ by $R^{-1}\d$ and $\gamma_{\sigma+Rs}$, respectively, we may assume that $\sigma=0$ and $\d(p,\gamma_0)=1$. Let
\[
 m:=\gamma_0,\quad a:=\gamma_h,\quad b:=\gamma_{-h},\qquad r_a:=\d(p,a),\quad r_b:=\d(p,b).
\]
Then, for all sufficiently small $h>0$,
\begin{equation}\label{eq:contact}
 r_a^2+r_b^2\leq2(1+\beta h^2),\qquad r_a+r_b\geq2, 
\end{equation}
where the second inequality follows from \eqref{eq:conv}.

\smallskip\noindent
\textbf{Step 2.} Fix $T>0$ and set $\delta:=Th^2$. Take $h>0$ so small that $a,b$ belong to the neighborhood of $m$ in the hypothesis and $\delta<\min\{(2-\sqrt2)h,r_a,r_b\}$. Choose $a'\in[a,p]$ and $b'\in[b,p]$ such that $\d(a,a')=\d(b,b')=\delta$.
Let
\[
 S:=\d^2(m,a')+\d^2(m,b'),\qquad C:=\d(a',b').
\]
Since $\d(b,a'),\d(a,b')\geq2h-\delta>\sqrt2\,h$,  Lemma~\ref{lem:one}, applied in both orders, gives
\[
 2S\leq \d^2(b,a')+\d^2(a,b')-4h^2+2\mu^{-1}\delta^2.
\]
Applying the definition of $K$ to the pairs $(a,a')$ and $(b,b')$, we also obtain
\[
 |4h^2-\d^2(a,b')-\d^2(a',b)+C^2|\leq2K\delta^2 .
\]
Consequently,
\begin{equation}\label{eq:both}
 2S\leq C^2+2B\delta^2 .
\end{equation}
By the Ptolemy inequality applied to $p,m,a',b'$,  the Cauchy--Schwarz inequality and \eqref{eq:contact}, we have
\[
 \begin{aligned}
 C^2\leq\big[(r_b-\delta)\d(m,a')+(r_a-\delta)\d(m,b')\big]^2\leq\big[(r_a-\delta)^2+(r_b-\delta)^2\big]S\leq2(1+\beta h^2-2\delta+\delta^2)S .
 \end{aligned}
\]
Moreover, since $\d(m,a)=\d(m,b)=h$, we have $S\geq2(h-\delta)^2>0.$ Combining these estimates with \eqref{eq:both}, we obtain
\[
 \beta h^2\geq2\delta-\delta^2-\frac{B\delta^2}{S}
 \geq 2\delta-\delta^2-\frac{B\delta^2}{2(h-\delta)^2}.
\]
We substitute $\delta=Th^2$, divide by $h^2$ and let $h\downarrow0$. Since $T>0$ is arbitrary, we obtain
\[
 \beta\geq\max_{T>0}\left(2T-\frac{BT^2}{2}\right)
 =\frac2B,
\]
contrary to the choice of $\beta$.
\end{proof}

The following is an immediate consequence of \eqref{eq:strong}. If $H$ is a convex combination of squared distance functions and attains its minimum on a convex set $C$ at $z$, then
\begin{equation}\label{eq:min-growth}
 H(w)\geq H(z)+\lambda \d^2(z,w),\qquad w\in C .
\end{equation}
Indeed, along a constant-speed geodesic $\gamma:[0,1]\to C$ from $z$ to $w$, we have
\[
 H(z)\leq H(\gamma_t)\leq (1-t)H(z)+tH(w)-\lambda t(1-t)\d^2(z,w) .
\]
After division by $t>0$, the desired estimate follows as $t\downarrow0$.

\begin{corollary}\label{cor:product}
Under condition \textup{(iii)} of Theorem~\ref{zero theorem}, we have $\lambda>0$ and $\lambda K\geq1$.
\end{corollary}
\begin{proof}
Since every pair in $U\times U$ is a limit of stable pairs for each neighborhood $U$ as in \textup{(iii)}. By Proposition~\ref{prop:variance}, we know that \eqref{eq:V} holds with $\mu=1/1025$ for all such pairs.  Thus Proposition~\ref{prop:transfer} gives
\[
 \lambda\geq\frac{2}{1025+K}\geq\frac1{514}>0.
\]
For any $a,b\in X$ and any midpoint $m$ of $a,b$, the triangle inequality gives $J_{a,b}(p)\geq \d^2(a,b)/4=J_{a,b}(m)$. Applying \eqref{eq:min-growth} to $J_{a,b}$ on $X$, we obtain \eqref{eq:V} with $\mu=\lambda$. By Proposition~\ref{prop:transfer} again, we obtain
\[
 \lambda\geq\frac{2}{\lambda^{-1}+K},
\]
which yields $\lambda K\geq1$.
\end{proof}

\subsection{Directional derivatives and radial comparison}\label{sec:sharp}

For the first variation estimates below we assume $\lambda>0$. By \eqref{eq:min-growth} applied to $J_{a,b}$, each pair has a unique midpoint. Therefore, geodesics are unique by dyadic subdivision.

Fix a unit-speed geodesic $\alpha:[0,\tau_0]\to X$ with $\alpha_0=p$ and $\tau_0>0$. For $x\in X$, denote
\[
 R(x):=\d(p,x),\qquad D(x):=\lim_{\tau\downarrow0}\frac{\d(\alpha_\tau,x)-R(x)}{\tau},
 \qquad U(x):=R(x)D(x).
\]
By \eqref{eq:conv}, the difference quotient is nondecreasing in $\tau \in (0,\tau_0]$. Moreover  the triangle inequality gives $\d(\alpha_\tau,x)-R(x)\in [-\tau,\tau]$. Hence $D(x)$ exists, $|D(x)|\leq1$ and
\[
 U(x)=\lim_{\tau\downarrow0}\frac{F(\alpha_\tau,x)-F(p,x)}{\tau}.
\]
In particular, $U(p)=0$. The estimates below are independent of the choice of $p$ and $\alpha$.

For $0<\tau\leq\tau_0$, applying the Ptolemy inequality to $p,\alpha_\tau,x,y$ in both orders, we obtain
\[
 |R(y)\d(\alpha_\tau,x)-R(x)\d(\alpha_\tau,y)|\leq\tau \d(x,y).
\]
Dividing by $\tau$, and letting $\tau\downarrow0$, we obtain
\begin{equation}\label{eq:DP}
 |R(y)D(x)-R(x)D(y)|\leq \d(x,y).
\end{equation}
Since
\[
 U(x)-U(y)=R(y)D(x)-R(x)D(y)+(R(x)-R(y))(D(x)+D(y)),
\]
$U$ is $3$-Lipschitz. In particular $D=U/R$ is locally Lipschitz on $X\setminus\{p\}$.

\begin{lemma}\label{lem:radial}
The following statements hold.
\begin{enumerate}
\item For $x\ne p$, $D$ is constant on $[p,x]\setminus\{p\}$.
\item Let $x_0\in[p,x]$ with $R(x_0)=\rho<R(x)$. Then
\begin{equation}\label{eq:pyth}
 \d^2(x,w)\geq \d^2(x,x_0)+\lambda \d^2(x_0,w)
 \qquad\text{for all }w\in\overline B(p,\rho).
\end{equation}
\end{enumerate}
\end{lemma}
\begin{proof}
For \textup{(i)}, fix $z\in(p,x)$ and let $a:=\d(p,z)$, $b:=\d(z,x)$. For $0<\tau<a$ we have $\d(\alpha_\tau,x)\geq a+b-\tau>b$. Choose $z_\tau\in[\alpha_\tau,x]$ with $\d(x,z_\tau)=b$. To see that $z_\tau\to z$, observe that
\[
 a\leq \d(p,z_\tau)\leq\tau+\d(\alpha_\tau,x)-b\leq a+2\tau .
\]
By the Cauchy--Schwarz inequality and the triangle inequality,
\[
 H(w):=\frac{b\,\d^2(p,w)+a\,\d^2(x,w)}{a+b}\geq \frac{ab}{(a+b)^2}\big(\d(p,w)+\d(x,w)\big)^2\geq ab=H(z).
\]
Hence \eqref{eq:min-growth} gives $\lambda \d^2(z,z_\tau)\leq H(z_\tau)-ab\to0$. Applying the Ptolemy inequality, we obtain
\[
 a\,\d(\alpha_\tau,z)\leq \d(p,z_\tau)\d(\alpha_\tau,z)\leq a\,\d(\alpha_\tau,z_\tau)+\tau \d(z,z_\tau).
\]
Consequently,
\[
 0\leq \d(\alpha_\tau,z)-\big(\d(\alpha_\tau,x)-b\big)\leq\frac{\tau}{a}\d(z,z_\tau)=o(\tau),
\]
which implies $D(z)=D(x)$.

For \textup{(ii)}, observe that for every
$z\in\overline B(p,\rho)$,
\[
 \d(x,z)\geq\d(p,x)-\d(p,z)\geq\d(p,x)-\rho=\d(x,x_0).
\]
Thus $x_0$ minimizes $\d^2(x,\cdot)$ on $\overline B(p,\rho)$, which is convex by \eqref{eq:conv}. The estimate \eqref{eq:pyth} now follows from \eqref{eq:min-growth}.
\end{proof}

\subsection{Comparison on two concentric spheres}

We now estimate the variation of $D$ along a geodesic. In order to apply the same estimate in Section~\ref{sec:change}, we put
\[
 j_c(r):=s_c(r)s_c'(r)=
 \begin{cases}\sinh(cr)/c & \text{if }c>0,\\ r & \text{if }c=0,\end{cases}
\]
and consider the inequality
\begin{equation}\label{eq:inf}
 \big|s_c'(R(x))s_c(R(y))D(x)-
 s_c(R(x))s_c'(R(y))D(y)\big|
 \leq (1+o(1))\d(x,y)
\end{equation}
as $x,y\to z\ne p$ with $x\ne y$. For $c=0$ this follows from \eqref{eq:DP}. For $c>0$, applying \eqref{PT condition} to $p,\alpha_\tau,x,y$ in both orders and differentiating at $\tau=0$ as above gives the upper bound $s_c(\d(x,y))$ whenever $\PT_{-c^2}$ holds. We will also deduce \eqref{eq:inf} from \eqref{eq:mixed}.

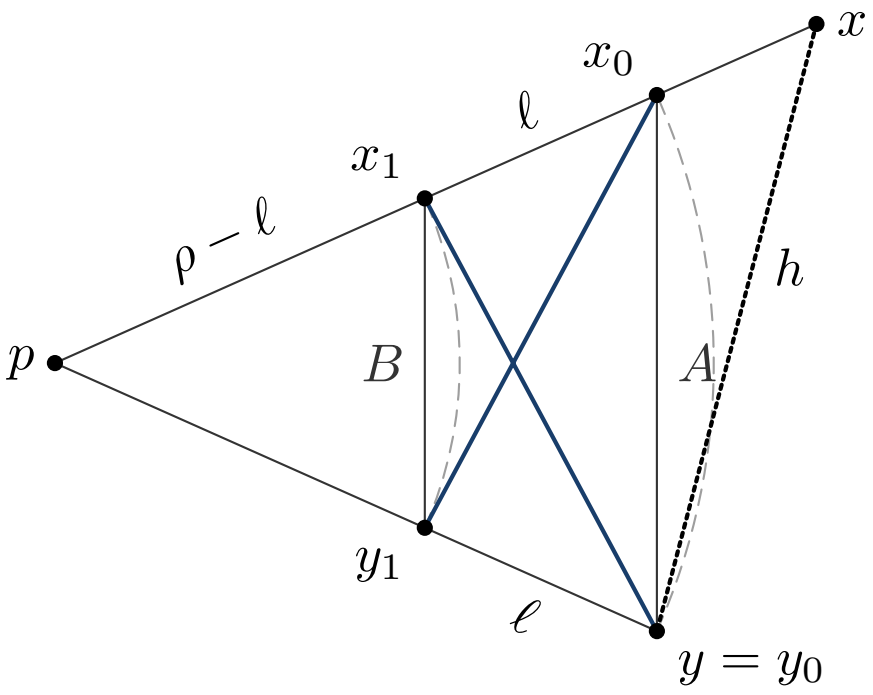
\begin{figure}[htb]
\centering
\begin{tikzpicture}[scale=1.05, line cap=round, font=\small]
\coordinate (p) at (0,0);
\coordinate (x) at (24:5.25);
\coordinate (xo) at (24:4.15);
\coordinate (yo) at (-24:4.15);
\coordinate (xi) at (24:2.55);
\coordinate (yi) at (-24:2.55);
\draw[black!38,densely dashed] (-24:4.15) arc(-24:24:4.15);
\draw[black!38,densely dashed] (-24:2.55) arc(-24:24:2.55);
\draw[black!80] (p)--(x) (p)--(yo);
\draw[black!80] (xo)--node[pos=.5,right] {$A$} (yo);
\draw[black!80] (xi)--node[pos=.5,left] {$B$} (yi);
\draw[densely dotted,thick] (x)--node[pos=.40,right] {$h$} (yo);
\draw[ink,thick] (xi)--(yo) (yi)--(xo);
\path (p)--node[above,sloped] {$\rho-\ell$} (xi)
 (xi)--node[above,sloped] {$\ell$} (xo)
 (yi)--node[below,sloped] {$\ell$} (yo);
\foreach \point in {p,x,xo,yo,xi,yi}{\fill (\point) circle(1.45pt);}
\node[left] at (p) {$p$};
\node[right] at (x) {$x$};
\node[above left] at (xo) {$x_0$};
\node[below right] at (yo) {$y=y_0$};
\node[above left] at (xi) {$x_1$};
\node[below left] at (yi) {$y_1$};
\end{tikzpicture}
\caption{The configuration in Lemma~\ref{lem:angular} when $R(x)>R(y)$. The crossed chords join $x_0$ to $y_1$ and $x_1$ to $y_0$.}
\label{fig:cross}
\end{figure}

\begin{lemma}\label{lem:angular}
Suppose $\lambda>0$ and \eqref{eq:inf} holds at every $z\ne p$. Let $\gamma$ be a unit-speed geodesic whose image does not contain $p$. Denote
$r:=R\circ\gamma$ and $u:=D\circ\gamma$. Then
\begin{equation}\label{eq:ang}
 \lambda j_c(r)|u'|\leq\sqrt{1-u^2}\sqrt{1-(r')^2}
 \qquad\text{a.e.}.
\end{equation}
\end{lemma}
\begin{proof}
Since $r$ and $u$ are locally Lipschitz, it suffices to consider an interior point $t$ at which both functions are differentiable. Let $h>0$ be sufficiently small and set
\[
 x:=\gamma_t,\qquad y:=\gamma_{t+h},\qquad\rho:=\min\{R(x),R(y)\}.
\]

\smallskip\noindent
\textbf{Step 1.} Choose $x_0\in[p,x]$ and $y_0\in[p,y]$ satisfying $R(x_0)=R(y_0)=\rho$ and denote $A:=\d(x_0,y_0)$ (see Figure~\ref{fig:cross}). By Lemma~\ref{lem:radial}\textup{(ii)},
\begin{equation}\label{eq:outer}
 \lambda A^2\leq h^2-(R(x)-R(y))^2.
\end{equation}
Indeed, if $R(x)>R(y)$, apply \eqref{eq:pyth} with $w=y=y_0$. The case $R(y)>R(x)$ is symmetric, and for equal radii we use $\lambda\leq1$.

Fix $q>0$ and set $\ell:=qh$. For $h$ sufficiently small, $\ell<\rho$. Take $x_1\in[p,x_0]$ and $y_1\in[p,y_0]$ with $R(x_1)=R(y_1)=\rho-\ell$ and let $B:=\d(x_1,y_1)$. By \eqref{eq:pyth} and the Ptolemy inequality,
\[
 \d^2(y_0,x_1)\geq\ell^2+\lambda B^2,\qquad
 \d(x_0,y_1)\d(y_0,x_1)\leq\ell^2+AB .
\]
Thus the Cauchy--Schwarz inequality gives
\begin{equation}\label{eq:cross}
 \d^2(x_0,y_1)\leq \frac{(\ell^2+AB)^2}{\ell^2+\lambda B^2} \leq \ell^2+\frac{A^2}{\lambda}.
\end{equation}
The same bound holds for $\d^2(x_1,y_0)$.

\smallskip\noindent
\textbf{Step 2.} By Lemma~\ref{lem:radial}\textup{(i)},
\[
 a:=D(x)=D(x_0)=D(x_1),\qquad b:=D(y)=D(y_0)=D(y_1).
\]
Set $P:=s_c'(\rho)s_c(\rho-\ell)$ and $Q:=s_c(\rho)s_c'(\rho-\ell)$.
As $h\downarrow0$, both $(x_0,y_1)$ and $(x_1,y_0)$ converge to $(x,x)$. We apply \eqref{eq:inf} to each pair and use \eqref{eq:cross} to obtain
\[
 \begin{aligned}
 \frac{P+Q}{2}|a-b|+\frac{|P-Q|}{2}|a+b|=\max\{|Pa-Qb|,|Qa-Pb|\}\leq (1+o(1))\sqrt{\ell^2+A^2/\lambda}.
 \end{aligned}
\]
By the addition formula, $Q-P=s_c(\ell)$. Moreover, $(P+Q)/2\to j_c(r(t))$ and $s_c(\ell)/h\to q$. We divide by $h$ and let $h\downarrow0$. In view of \eqref{eq:outer}, we obtain
\[
 j_c(r)|u'|+q|u|
 \leq\sqrt{q^2+\frac{1-(r')^2}{\lambda^2}},
\]
where all functions and their derivatives are evaluated at $t$. Since $q>0$ is arbitrary, \eqref{eq:ang} follows from
\[
 \inf_{q>0}\{\sqrt{q^2+v^2}-qw\}=v\sqrt{1-w^2},
 \qquad v\geq0,\quad 0\leq w\leq1 .
\]
Here the boundary cases follow by taking $q\downarrow0$ or $q\to\infty$.
\end{proof}

\begin{proposition}\label{prop:sharp}
For a geodesic Ptolemy space with $\lambda>0$, we have
\[
 K\leq \frac{3-\lambda}{1+\lambda}.
\]
\end{proposition}
\begin{proof}
In the notation of Lemma~\ref{lem:angular}, set $v:=r'$ and $k:=(ru)'$. Applying \eqref{eq:ang} with $c=0$, we obtain
\[
 \lambda|k-uv|=\lambda r|u'|\leq\sqrt{(1-u^2)(1-v^2)}\leq1-|uv|,\quad\text{a.e.}.
\]
 On the other hand, \eqref{eq:DP} gives
\[
 |r(t)u(t+h)-r(t+h)u(t)|\leq |h|,
\]
and hence $|k-2uv|=|ru'-uv|\leq1$. Therefore
\[
 \lambda|k|\leq1-(1-\lambda)|uv|\leq1-\tfrac12(1-\lambda)(|k|-1).
\]
It follows that $|k|\leq L:=(3-\lambda)/(1+\lambda)$ a.e.. Integrating along $\gamma$ gives $\Lip U\leq L$, uniformly in $p$ and $\alpha$. For a segment containing $p$, the same estimate follows from $U(p)=0$, $|U|\leq R$ and $L\geq1$.

Finally let $\eta$ be the unit-speed geodesic from $a$ to $b$. For fixed $x,y\in X$ the function $g(s):=F(\eta_s,x)-F(\eta_s,y)$ is Lipschitz. At each $s<\d(a,b)$ its right derivative equals $U(x)-U(y)$ with $p=\eta_s$ and $\alpha_\tau=\eta_{s+\tau}$. Thus $|g'_+(s)|\leq L\,\d(x,y)$. Integration yields
\[
 |F(a,x)-F(a,y)-F(b,x)+F(b,y)|\leq L\,\d(a,b)\d(x,y),
\]
which proves the assertion by \eqref{eq:K}.
\end{proof}

\begin{proof}[Proof of the equivalences in Theorem~\ref{zero theorem}]
For \textup{(i)}$\Rightarrow$\textup{(ii)}, let $m$ be the midpoint of $a,b$. If $p\in L_\eps(a,b)$, by the $\CAT(0)$ midpoint inequality (see \cite[(2.1)]{Sato}), we have
\[
 \d^2(p,m)\leq J_{a,b}(p)-\tfrac14\d^2(a,b)\leq \d(a,b)\eps+\eps^2,
\]
which proves \eqref{sharp diam inequality} and hence \textup{(ii)}. The implication \textup{(ii)}$\Rightarrow$\textup{(iii)} is immediate.

Assume \textup{(iii)} and exclude the trivial case of a singleton. Combining Corollary~\ref{cor:product} and Proposition~\ref{prop:sharp}, we obtain
\[
 1\leq\lambda K\leq\frac{\lambda(3-\lambda)}{1+\lambda}
  =1-\frac{(1-\lambda)^2}{1+\lambda}.
\]
It follows that $\lambda=K=1$. Since $X$ is geodesic, the characterization of $\CAT(0)$ spaces by Berg and Nikolaev \cite[Corollary~3]{BN} implies that $X$ is $\CAT(0)$, which proves \textup{(i)}.
\end{proof}

\subsection{Local compactness and midpoint maps}

\begin{proof}[Completion of the proof of
Theorem~\ref{zero theorem}] 
Fix $o\in X$ and choose $r>0$ such that $\overline B(o,r)$ is compact. By \eqref{eq:conv}, this ball is convex and hence uniquely geodesic by \cite[Theorem~1.2]{FLS}.

For $a,b\in B(o,r/4)$ and all sufficiently small $\eps>0$, the sets $L_\eps(a,b)$ are contained in $\overline B(o,r)$. They are nested compact sets whose intersection consists of a single point. Thus $\diam L_\eps(a,b)\to0$ as $\eps\downarrow0$. The conclusion follows from \textup{(iii)}.
\end{proof}

Recall that a midpoint map on $U\subset X$ assigns to each $(x,y)\in U\times U$ a midpoint of $x,y$ in $X$. Foertsch, Lytchak and Schroeder \cite[Theorem~4.2]{FLS} proved that the existence of a continuous midpoint map on a geodesic Ptolemy space implies uniqueness of geodesics. Esp\'inola and Nicolae \cite[Theorem~4.1]{ENU} proved that a geodesic Ptolemy space admitting a uniformly continuous midpoint map is uniformly convex, answering a question raised in \cite{EN}. Here, we show that local uniform continuity of the midpoint map suffices to ensure that $X$ is $\CAT(0)$.

\begin{corollary}\label{cor:local}
Let $X$ be a geodesic Ptolemy space. If each point has a neighborhood admitting a uniformly continuous midpoint map, then $X$ is $\CAT(0)$.
\end{corollary}
\begin{proof}
Fix $o\in X$ and choose $R>0$ such that $Y:=\overline B(o,R)$ is contained in a neighborhood admitting a uniformly continuous midpoint map. By \eqref{eq:conv}, $Y$ is convex and the restriction of this map takes values in $Y$.

Let $a,b\in B(o,R/4)$ with $\d(a,b)=2h>0$. Suppose that $(a,b)$ is unstable. Then there exist $\eps_n\downarrow0$ and $x_n,y_n\in L_{\eps_n}(a,b)$ such that $\d(x_n,y_n)\geq C>0$. For all sufficiently large $n$, we have $x_n,y_n\in Y$ and $h+\eps_n\in[h,2h]$.

By \cite[Corollary~4.4]{ENU}, there exists $\delta>0$, independent of $n$, such that the midpoint $z_n$ of $x_n,y_n$ satisfies
\[
 \max\{\d(a,z_n),\d(b,z_n)\}\leq(1-\delta)(h+\eps_n)<h
\]
for all sufficiently large $n$, a contradiction. The conclusion follows from Theorem~\ref{zero theorem}\textup{(iii)}.
\end{proof}

It remains unclear whether the same conclusion holds under the weaker assumption of continuity of the midpoint map, as asked in \cite{EN}.

\begin{corollary}\label{cor:sigma}
A complete geodesic Ptolemy space in which each point has a $\sigma$-compact neighborhood is $\CAT(0)$.
\end{corollary}
\begin{proof}
Let $\mathcal S$ be the set of midpoints of unstable pairs and suppose $\mathcal S\ne\varnothing$. It is obvious that $\overline{\mathcal S}$ is complete. In a nonempty relatively open subset contained in a $\sigma$-compact neighborhood, the Baire category theorem \cite[Theorem~48.2]{Munkres} gives a nonempty relatively open set contained in one of the compact sets. By the property of density, we can choose $x\in\mathcal S$ and $r>0$ such that $\overline{\mathcal S}\cap\overline B(x,r)$ is compact.

Let $x$ be a midpoint of an unstable pair $(a,b)$. As in Corollary~\ref{cor:local}, choose $y_n\in L_{\eps_n}(a,b)$ with $\eps_n\downarrow0$ and $\d(x,y_n)=C\in(0,r/4)$ fixed. By \eqref{eq:propagation}, the pair $(x,y_n)$ is unstable for all sufficiently large $n$. Moreover, its midpoints belong to $\mathcal S\cap\overline B(x,r)$ and to $L_{\eps_n}(a,b)$. A subsequence therefore converges to a midpoint $y$ of $a,b$ with $\d(x,y)=C/2$.

Let $z_s$ be as in Lemma~\ref{lem:separation}, applied to the midpoints $x$ and $y$ of $a$ and $b$. Then $\d(a,z_s)=\d(a,b)/2+s/2$ and $ \d(b,z_s)=\d(a,b)/2-s/2.$ Moving $z_s$ towards $a$ by $s/2$ gives a midpoint of $a,b$ in $\mathcal S\cap\overline B(x,r)$ for small $s$. Thus along a sequence $s\downarrow0$, $z_s$ converges to a midpoint of $x$ and $y$, which contradicts \eqref{eq:sep}. Hence $\mathcal S=\varnothing$ and the conclusion follows from Theorem~\ref{zero theorem}.
\end{proof}

\section{The Ptolemy inequality in negative curvature}\label{sec:change}

In this section, we will prove Theorem~\ref{negative theorem}. For any $c>0$, we first show that a geodesic $\PT_{-c^2}$-space satisfies both the usual Ptolemy inequality and \eqref{stability condition}. By Theorem~\ref{zero theorem}, this gives $\CAT(0)$ comparison. To obtain the prescribed upper curvature
bound $-c^2$, we shall apply Lemma~\ref{lem:angular} with $\lambda=1$.

\subsection{Dependence on the curvature parameter}

Consider a quadrilateral with side lengths $a,b,a',b'$ in cyclic order and diagonal lengths $e,f$. Define
\[
 \Delta_c:=s_c(e)s_c(f)-s_c(a)s_c(a')-s_c(b)s_c(b'),\qquad c\geq0.
\]
G\'omez and M\'emoli \cite[Question~2]{GM} introduced the $\kappa$-Ptolemaic defect of a metric space by taking the supremum over all quadruples, up to a different normalization. Miao and Schroeder \cite[Proposition~3.5]{MSH} showed that the asymptotic $\PT_\kappa$ condition implies the asymptotic $\PT_{\kappa'}$ condition whenever $\kappa<\kappa'<0$. The following proposition gives a pointwise monotonicity estimate for the positive part of $\Delta_c$.

\begin{proposition}\label{prop:monotone}
Let $0\leq s<t$. Then for every ordered quadruple in a metric space,
\begin{equation}\label{eq:monotone}
 (\Delta_s)_+\leq(\Delta_t)_+ .
\end{equation}
In particular, every $\PT_{-t^2}$-space is a $\PT_{-s^2}$-space.
\end{proposition}

\begin{proof}
It suffices to consider the case $\Delta_s>0$. In particular, the four points are distinct. Denote $S:=s_s$, $T:=s_t$ and $\phi:=T\circ S^{-1}$.

\textbf{Step 1.} We claim that $\phi$ is convex, $\phi'\geq1$ and $v\mapsto\log\phi(e^v)$ is convex. Indeed, $ \phi'(S(r))=\cosh(tr/2)/\cosh(sr/2)$ is nondecreasing in $r\geq0$ and equals $1$ at $r=0$. For $s>0$ and $v=\log S(r)$, we have
\[
 \begin{aligned}
 \frac{\mathrm{d}}{\mathrm{d}v}\log\phi(e^v)
=\frac{t\tanh(sr/2)}{s\tanh(tr/2)},\qquad
 \frac{\mathrm{d}}{\mathrm{d}r}\log\frac{t\tanh(sr/2)}{s\tanh(tr/2)}
 =\frac{s}{\sinh(sr)}-\frac{t}{\sinh(tr)}\geq0 .
 \end{aligned}
\]
If $s=0$, the two convexity assertions follow by pointwise convergence as $s\downarrow0$. Consequently, for each $Q>0$,
\begin{equation}\label{eq:fixed-product}
 x\longmapsto\phi(x)\phi(Q/x)
 \quad\text{is nonincreasing on }(0,\sqrt Q\,].
\end{equation}
Indeed, its logarithm is convex in $\log x$ and symmetric about $\tfrac12\log Q$.

\smallskip\noindent
\textbf{Step 2.} Relabel the points so that $a\geq a'$ and $b\geq b'$. Let $e$ be the diagonal joining the endpoints of the two consecutive sides of lengths $a',b'$, so that $e\leq a'+b'$. Set
\[
 \begin{gathered}
 A:=S(a),\quad B:=S(b),\quad C:=S(a'),\quad D:=S(b'),\\
 Q:=AC+BD,\qquad M:=S(a'+b'),\qquad E:=\min\{\sqrt Q,M\}.
 \end{gathered}
\]
Since $S(f)>Q/S(e)$, $\phi'\geq1$ and $\phi(x)\geq x$, we obtain
\[
 \begin{aligned}
 T(e)T(f)-\phi(S(e))\phi(Q/S(e))&\geq S(e)\big(S(f)-Q/S(e)\big)=\Delta_s .
 \end{aligned}
\]
By \eqref{eq:fixed-product} and $\min\{S(e),Q/S(e)\}\leq E$, it suffices to prove
\begin{equation}\label{eq:side-products}
 \phi(A)\phi(C)+\phi(B)\phi(D)\leq\phi(E)\phi(Q/E).
\end{equation}

\smallskip\noindent
\textbf{Step 3.} Fix $C,D,Q$ and vary $(A,B)$ subject to
\[
 AC+BD=Q,\quad A\geq C,\quad B\geq D,\quad
 |S^{-1}(A)-S^{-1}(B)|\leq a'+b'.
\]
The last inequality holds for the original quadruple by the triangle inequality. Along the line $AC+BD=Q$, the difference $S^{-1}(A)-S^{-1}(B)$ is increasing in $A$. Thus the admissible set is a closed segment. Since the left-hand side of \eqref{eq:side-products} is convex on this segment, it remains to consider its endpoints. Up to interchanging $(a,a')$ and $(b,b')$, there are two cases.

\smallskip
\noindent\textup{(i)} If $a=b+a'+b'$, the addition formula gives
\[
 Q=S(a'+b')S(b+a')\geq M^2 .
\]
Hence $E=M$. Applying the same identity to $T$, we have
\[
 \phi(E)\phi(Q/E)=T(a'+b')T(b+a') =T(a)T(a')+T(b)T(b').
\]

\noindent\textup{(ii)} If $a=a'$, then $b\leq 2a'+b'$ and
\[
 Q\leq S(a')^2+S(2a'+b')S(b')=M^2 .
\]
Let $S(u)=\sqrt Q=E$. Then $0<u-a'\leq b'\leq b$ and
\[
 S(u-a')S(u+a')=S(u)^2-S(a')^2=S(b')S(b).
\]
Applying \eqref{eq:fixed-product} with this last product in place of $Q$, we obtain
\[
 T(u)^2-T(a')^2=T(u-a')T(u+a')\geq T(b')T(b).
\]
This proves \eqref{eq:side-products} and hence \eqref{eq:monotone}.
\end{proof}

We next show that for $c>0$ the inequality \eqref{PT condition} also controls the distance between two approximate midpoints.

\begin{lemma}\label{lem:negative-mid}
Let $c>0$ and let $X$ be a $\PT_{-c^2}$-space with approximate midpoints. Then for any $a\ne b$ and $x,y\in L_\eps(a,b)$, \eqref{eq:introlens} holds. In particular, the completion of $X$ is geodesic and satisfies
\eqref{stability condition}.
\end{lemma}

\begin{proof}
Denote $D:=\d(a,b)$ and assume that $\ell:=\d(x,y)>0$. For any $\delta>0$, choose $z\in L_\delta(x,y)$. Since $\max\{\d(a,z),\d(b,z)\}\geq D/2$, by \eqref{PT condition} with $x,y,z,w$ for $w\in\{a,b\}$, we obtain
\[
 \begin{aligned}
 s_c(\ell)s_c(D/2)\leq s_c(\ell)\max_{w\in\{a,b\}}s_c(\d(w,z))\leq 2s_c(D/2+\eps)s_c(\ell/2+\delta).
 \end{aligned}
\]
Since $s_c(\ell)=2s_c(\ell/2)\cosh(c\ell/4)$, the limit as $\delta\downarrow0$ yields \eqref{eq:introlens}.

By density, the completion also has approximate midpoints and satisfies \eqref{PT condition}.  Hence \eqref{eq:introlens} implies \eqref{stability condition}, so any sequence $x_n\in L_{1/n}(a,b)$ is Cauchy and converges to a midpoint of $a,b$. The conclusion follows by dyadic subdivision and completeness.
\end{proof}

\subsection{A characterization by mixed derivatives}\label{sec:hyperbolic}

Fix $c>0$. Given two unit-speed geodesics $\alpha:I\to X$ and $\beta:J\to X$ defined on compact intervals with disjoint images, we denote
\[
 r(s,t):=\d(\alpha_s,\beta_t),\qquad g(s,t):=\log s_c(r(s,t)),\qquad \Psi(s,t):=\frac{1}{s_c(r(s,t))^2}.
\]

\begin{theorem}\label{thm:mixed}
Let $(X,\d)$ be a $\CAT(0)$ space. Then $X$ is $\CAT(-c^2)$ if and only if for every such pair $\alpha,\beta$ we have
\begin{equation}\label{eq:mixed}
 \left|\partial_s\partial_t\log s_c(r)\right|
 \leq\frac{1}{s_c(r)^2}
\end{equation}
in the sense of distributions on $I^\circ\times J^\circ$.
\end{theorem}

Here \eqref{eq:mixed} means that $-\Psi\leq\partial_s\partial_t g\leq \Psi$. Equality in the absolute value holds for disjoint subsegments of the same geodesic, since $(\log s_c)''=-s_c^{-2}$. On the other hand, consider the parallel segments $\alpha_s=(s,0)$ and $\beta_t=(t,R)$ in $\R^2$, where $s,t\in[0,1]$ and $R>0$. Since $r(s,t)=\sqrt{(s-t)^2+R^2}$, we have
\[
 \frac{|\partial_s\partial_t g(s,s)|}{\Psi(s,s)}=\frac{s_c(R)s_c'(R)}{R}=\frac{\sinh(cR)}{cR}>1\qquad\text{for }0<s<1 .
\]
By continuity, for every $c>0$, the inequality fails on an open set. 

\begin{lemma}\label{lem:log}
Let $\alpha$ and $\beta$ be as above. Then \eqref{eq:mixed} is equivalent to
\begin{equation}\label{eq:rect}
 \big|g(s_1,t_1)-g(s_1,t_0)-g(s_0,t_1)+g(s_0,t_0)\big|\leq\int_{s_0}^{s_1}\int_{t_0}^{t_1}\Psi(s,t)\dd t\dd s
\end{equation}
for every rectangle $[s_0,s_1]\times[t_0,t_1]\subset I\times J$. Moreover, \eqref{PT condition} implies \eqref{eq:rect}. If $X$ is $\CAT(0)$ and \eqref{eq:rect} holds for all such $\alpha,\beta$, then \eqref{eq:inf} holds.
\end{lemma}

\begin{proof}
\textbf{Step 1.} Suppose first that \eqref{eq:mixed} holds. Then, on any interior rectangle, convolution with a nonnegative smooth approximate identity $\eta_\delta$ gives $ |\partial_s\partial_t(g*\eta_\delta)|\leq \Psi*\eta_\delta$ for all sufficiently small $\delta>0$. Integration over the rectangle yields \eqref{eq:rect} in the limit as $\delta\downarrow0$. The estimate extends to the boundary by continuity. Conversely, divide \eqref{eq:rect} by $(s_1-s_0)(t_1-t_0)$ and let both side lengths tend to zero. As functions of $(s_0,t_0)$, the signed difference quotients converge to $\partial_s\partial_t g$ in the sense of distributions, while the averages of $\Psi$ converge locally uniformly to $\Psi$. Both inequalities therefore pass to the limit against any nonnegative test function, which proves \eqref{eq:mixed}.

\textbf{Step 2.} Denote $h:=s_1-s_0$, $k:=t_1-t_0$ and
\[
 P:=s_c\big(r(s_0,t_0))s_c(r(s_1,t_1)\big),\qquad Q:=s_c\big(r(s_0,t_1))s_c(r(s_1,t_0)\big).
\]
The signed difference in \eqref{eq:rect} equals the logarithm of the cross ratio $P/Q$. Two applications of \eqref{PT condition}, with $P$ and $Q$ interchanged, yield
\[
 \left|\log\frac{P}{Q}\right|
 \leq\frac{|P-Q|}{\min\{P,Q\}}
 \leq\frac{s_c(h)s_c(k)}{\min\{P,Q\}} .
\]
Subdivide the rectangle into smaller rectangles and sum the estimates. The signed differences telescope. Since $\min r>0$ and $s_c(h)/h\to1$ as $h\downarrow0$, the sum of the upper bounds converges to the integral in \eqref{eq:rect} as the mesh tends to zero.

\textbf{Step 3.} Let $\alpha$ start at $p$ and let $R,D$ be as in Section~\ref{sec:sharp}. Fix $z\ne p$ and let $x,y\to z$ with $x\ne y$. The unit-speed geodesic $\beta$ from $x$ to $y$ is disjoint from a fixed short initial segment of $\alpha$ for $x,y$ sufficiently close to $z$. Applying \eqref{eq:rect} to $[0,\tau]\times[0,\d(x,y)]$, dividing by $\tau$ and letting $\tau\downarrow0$, we obtain
\[
 \left|\frac{s_c'(R(x))}{s_c(R(x))}D(x)
       -\frac{s_c'(R(y))}{s_c(R(y))}D(y)\right|
 \leq\int_0^{\d(x,y)}\frac{\dd t}{s_c(\d(p,\beta_t))^2}.
\]
Since $\sup_t \d(\beta_t,z)\leq \d(x,y)+\d(x,z)\to0$, multiplication by $s_c(R(x))s_c(R(y))$ gives \eqref{eq:inf}.
\end{proof}

\begin{proof}[Proof of Theorem~\ref{thm:mixed}]
Every $\CAT(-c^2)$ space satisfies \eqref{PT condition}, so necessity follows from Lemma~\ref{lem:log}. Conversely, suppose that \eqref{eq:mixed} holds.

Fix $p,x,y\in X$ with $x,y\ne p$. Let $\alpha$ be the unit-speed geodesic from $p$ to $x$ and denote by $D$ the corresponding directional derivative. For $A:=\d(p,x)$ and $B:=\d(p,y)$, we claim that
\begin{equation}\label{eq:hinge}
 \cosh(c\,\d(x,y))\geq \cosh(cA)\cosh(cB)+\sinh(cA)\sinh(cB)D(y).
\end{equation}
If $p\in[x,y]$, this follows from $D(y)\leq1$. If $x=y$, equality holds since $D(x)=-1$.

Otherwise, let $\gamma:[0,\d(x,y)]\to X$ be the unit-speed geodesic from $x$ to $y$. Set $r(t):=\d(p,\gamma_t)$ and $u(t):=D(\gamma_t)$. Since $p\notin[x,y]$, both $r$ and $u$ are Lipschitz. By Lemmas~\ref{lem:log} and~\ref{lem:angular} with $\lambda=1$,
\[
 j_c(r)^2(u')^2\leq (1-u^2)(1-(r')^2)\qquad\text{a.e.}.
\]
In the hyperbolic plane of curvature $-c^2$, consider the curve with polar coordinates $(r(t),\theta(t))$, where $\theta(t):=\arccos(-u(t))$. To estimate its length, denote $\theta_\eps:=\arccos(-(1-\eps)u)$ for $0<\eps<1$. Since the metric in polar coordinates is $\dd r^2+j_c(r)^2\dd\theta^2$, we have
\[
 (r')^2+j_c(r)^2(\theta_\eps')^2\leq (r')^2+\frac{(1-\eps)^2(1-u^2)}{1-(1-\eps)^2u^2}(1-(r')^2)\leq1\qquad\text{a.e.}.
\]
Therefore, the Lipschitz curve $(r,\theta_\eps)$ has length at most $\d(x,y)$. The curves converge uniformly to $(r,\theta)$ as $\eps\downarrow0$, so the same bound holds by lower semicontinuity of length. Since the endpoints of the limit curve have polar coordinates $(A,0)$ and $(B,\arccos(-D(y)))$, the hyperbolic law of cosines yields \eqref{eq:hinge}.

The first variation formula for $\CAT(0)$ spaces \cite[Corollary~II.3.6]{BH} gives $D(y)=-\cos\angle_p(x,y)$. With this identity, \eqref{eq:hinge} becomes the hinge comparison for curvature $-c^2$, which is equivalent to the $\CAT(-c^2)$ condition by \cite[Proposition~II.1.7(5)]{BH}.
\end{proof}

\begin{proof}[Proof of Theorem~\ref{negative theorem}]
Write $\kappa=-c^2$ with $c>0$. Every $\CAT(-c^2)$ space satisfies \eqref{PT condition}, and this inequality passes to metric subspaces. This proves necessity in both assertions.

Conversely, suppose that $X$ satisfies \eqref{PT condition}. Let $Y$ denote $X$ in the first statement and its metric completion in the second. In the latter case, \eqref{PT condition} extends to $Y$ by continuity. Lemma~\ref{lem:negative-mid} ensures that $Y$ is geodesic and satisfies \eqref{stability condition} in either case. Proposition~\ref{prop:monotone} with $s=0$ and $t=c$ yields the ordinary Ptolemy inequality on $Y$, so $Y$ is $\CAT(0)$ by Theorem~\ref{zero theorem}. The desired curvature bound $-c^2$ now follows from Lemma~\ref{lem:log} and Theorem~\ref{thm:mixed}.
\end{proof}

In fact, Theorems~\ref{negative theorem} and~\ref{zero theorem} also give a local characterization. For $\kappa=0$ it is related to Kay's question \cite{Kay} on the local implications among the Ptolemy inequality, Busemann's midpoint inequality and the squared-distance midpoint inequality of Bruhat and Tits \cite{BT}.

\begin{corollary}\label{cor:kay}
Let $\kappa\leq0$ and $X$ be a geodesic space. Assume in addition that $X$ is locally compact if $\kappa=0$. Then $X$ is locally $\CAT(\kappa)$ if and only if every point has a neighborhood satisfying the $\PT_\kappa$ inequality \eqref{PT condition} in the restricted metric.
\end{corollary}
\begin{proof}
The forward implication follows directly by four-point comparison. Conversely, fix $o\in X$ and choose $r>0$ such that \eqref{PT condition} holds for every quadruple in $\overline B(o,2r)$. For $\kappa=0$, take $r$ small enough that this ball is compact. By Proposition~\ref{prop:monotone}, in either case the ball is Ptolemaic. For $x,y\in\overline B(o,r)$ and $z\in[x,y]$,
\[
 \d(o,z)\leq r+\min\{\d(x,z),\d(y,z)\}\leq r+\d(x,y)/2\leq2r .
\]
Therefore, \eqref{eq:conv} applies along $[x,y]$ in the larger ball and gives $\d(o,z)\leq r$. The smaller closed ball is geodesic, hence $\CAT(\kappa)$ by Theorem~\ref{negative theorem} or~\ref{zero theorem}. Its convex open ball $B(o,r)$ is also $\CAT(\kappa)$.
\end{proof}

\section{Ultratangents and dimension}\label{sec:consequences}

\subsection{Uniqueness of geodesics in ultratangents}\label{subsec:ultratangents}

Let $X$ be a geodesic Ptolemy space. Given $o\in X$, a sequence $\rho_j\downarrow0$ and a nonprincipal ultrafilter $\omega$ on $\mathbb N$, we call
\[
 X_{\omega,o,\rho}:=\lim_\omega(X,\rho_j^{-1}\d,o)
\]
an \emph{ultratangent} of $X$ at $o$. Its points are represented by sequences $(x_j)$ in $X$ with $\d(x_j,o)=O(\rho_j)$. If $x$ and $y$ are represented by $(x_j)$ and $(y_j)$, respectively, then
\[
 \d_\omega(x,y)=\lim_\omega\frac{\d(x_j,y_j)}{\rho_j}.
\]
Two sequences represent the same point if and only if this limit is zero. By taking constant-speed geodesics between representatives and passing to the limit in the Ptolemy inequality, we see that $X_{\omega,o,\rho}$ is again a geodesic Ptolemy space.

\begin{theorem}\label{thm:tangent}
Let $X$ be a complete geodesic Ptolemy space. Then $X$ is $\CAT(0)$ if and only if at each point of $X$ there exists a uniquely geodesic ultratangent.
\end{theorem}
\begin{proof}
Suppose first that $X$ is $\CAT(0)$. Every rescaling of $X$ is again $\CAT(0)$. Hence every ultratangent of $X$ is $\CAT(0)$ by \cite[Lemma~I.5.53 and Corollary~II.3.10(2)]{BH}, and is therefore uniquely geodesic.

Conversely, suppose that $X$ is not $\CAT(0)$. By Theorem~\ref{zero theorem}, there exist $a_0,b_0\in X$ with $W(a_0,b_0)>0$.

\smallskip\noindent
\textbf{Step 1.} We construct pairs $(a_i,b_i)$ inductively. Put
\[
 h_i:=\tfrac12 \d(a_i,b_i),\qquad \delta_i:=W(a_i,b_i)/h_i.
\]
Assume that $0<\delta_i\leq1$ and choose $x_n,y_n\in L_{1/n}(a_i,b_i)$ with $\d(x_n,y_n)\to\delta_i h_i$. By Proposition~\ref{prop:propagation},
\[
 \liminf_{n\to\infty}\frac{2W(x_n,y_n)}{\d(x_n,y_n)}
 \geq \frac{2}{\delta_i h_i}\frac{(\delta_i h_i)^2}{2h_i}
 =\delta_i .
\]
Taking $(a_{i+1},b_{i+1})=(x_n,y_n)$ for $n$ sufficiently large and using \eqref{eq:widthhalf}, we have
\begin{equation}\label{eq:scale}
 (1-2^{-i-2})\delta_i\leq\delta_{i+1}\leq1,\qquad
 \frac{\delta_i h_i}{4}\leq h_{i+1}\leq\frac{3h_i}{4},
\end{equation}
and $\d(u,v)\leq2h_i$ for $u\in\{a_i,b_i\}$, $v\in\{a_{i+1},b_{i+1}\}$. In particular,
\[
 \delta_*:=\inf_i\delta_i\geq \delta_0\prod_{i=0}^\infty(1-2^{-i-2})>0 .
\]

\noindent
\textbf{Step 2.} By completeness, $(a_i)$ and $(b_i)$ converge to the same point $o\in X$, with
\[
 \max\{\d(a_i,o),\d(b_i,o)\}\leq2\sum_{\ell\geq i}h_\ell\leq8h_i.
\]
Fix any $\rho_j\downarrow0$ and $\omega$ as above. For $j$ sufficiently large, choose $i=i(j)$ such that $h_{i+1}<\rho_j\leq h_i$. By \eqref{eq:scale},
\[
 1\leq h_i/\rho_j\leq4/\delta_* .
\]
Choose $u_j,v_j\in L_{h_i/j}(a_i,b_i)$ with $\d(u_j,v_j)\geq\delta_* h_i/2$, where $i=i(j)$. All four points are at distance $O(\rho_j)$ from $o$ and hence define points $a,b,u,v$ in the ultratangent. Since $h_i/(j\rho_j)\to0$, $u,v$ are midpoints of $a,b$ with $\d_\omega(u,v)\geq\delta_*/2$. Thus no ultratangent at $o$ is uniquely geodesic.
\end{proof}

The construction in Step~1 does not require completeness. As a consequence, one can test the $\CAT(0)$ condition on two copies of $X$ at a fixed distance from each other.

\begin{corollary}\label{cor:two}
Let $X$ be a geodesic metric space and fix $H>0$. Then $X$ is $\CAT(0)$ if and only if $X\times\{0,H\}$ with the Euclidean product metric is
Ptolemaic.
\end{corollary}
\begin{proof}
If $X$ is $\CAT(0)$, so is $X\times\R$ by adding the two midpoint inequalities. Hence its subspace $X\times\{0,H\}$ is Ptolemaic.

Conversely, $X$ is Ptolemaic by restriction. Fix $a,b\in X$ with $\d(a,b)=2h>0$ and choose $x_n,y_n\in L_{1/n}(a,b)$ such that $\d(x_n,y_n)\to W(a,b)$. Applying the Ptolemy inequality with diagonals joining $(a,0)$ to $(b,H)$ and $(x_n,0)$ to $(y_n,H)$, and letting $n\to\infty$, we obtain
\[
 \sqrt{4h^2+H^2}\sqrt{W(a,b)^2+H^2}\leq 2h^2+H^2,
 \qquad
 \frac{W(a,b)}h\leq\frac{2h}{\sqrt{4h^2+H^2}} .
\]
If $X$ were not $\CAT(0)$, Step~1 in the proof of Theorem~\ref{thm:tangent} would give $h_i\to0$ and $0<\delta_*\leq 2h_i/\sqrt{4h_i^2+H^2}$, a contradiction.
\end{proof}

\subsection{Covering dimension}

We now prove the assertion on dimension in Theorem~\ref{thm:dim}. We first construct finite sets in an ultratangent and then use the corresponding points in $X$ to obtain compact sets of arbitrarily large covering dimension.

\begin{lemma}\label{lem:table}
Let $Y$ be a geodesic Ptolemy space in which some pair has two distinct midpoints. For every integer $k\geq1$ there exist $h_1,\ldots,h_k>0$ such that, for every $\eta>0$, one can find $v_i^\pm\in Y$ satisfying
\begin{equation}\label{eq:table}
\begin{aligned}
 |\d(v_i^+,v_i^-)-2h_i|&<\eta&&\forall\,1\leq i\leq k,\\
 |\d(v_i^\sigma,v_j^\tau)-h_i|&<\eta&&\forall\,1\leq i<j\leq k,\ \sigma,\tau\in\{+,-\}.
\end{aligned}
\end{equation}
\end{lemma}

\begin{proof}
Consider the metric ultrapower $Z:=Y^\omega$ and identify $Y$ with the subspace of constant sequences. Choose $u_1^+,u_1^-\in Y$ having two distinct midpoints.

We construct inductively pairs $u_i^+,u_i^-\in Z$, each having two distinct midpoints. Set
\[
 h_i:=\frac12\d_Z(u_i^+,u_i^-),\qquad
 M_i:=L_0^Z(u_i^+,u_i^-).
\]
Choose distinct $u_{i+1}^+,u_{i+1}^-\in M_i$. By Lemmas~\ref{lem:separation} and~\ref{lem:ultrawidth},
\[
 \diam L_0^Z(u_{i+1}^+,u_{i+1}^-)
 =W_Z(u_{i+1}^+,u_{i+1}^-)
 \geq\frac{\d_Z^2(u_{i+1}^+,u_{i+1}^-)}{2h_i}>0.
\]
Thus the construction continues. Since each $M_i$ is convex by \eqref{eq:conv}, we have
$M_{i+1}\subset M_i$. Consequently,
\[
 \d_Z(u_i^\sigma,u_j^\tau)=h_i
 \qquad(1\leq i<j\leq k,\ \sigma,\tau\in\{+,-\}).
\]

Let $(v_{i,n}^\pm)_n$ represent $u_i^\pm$. Since only finitely many distances are involved, a single index $n$ suffices for \eqref{eq:table} to hold with $v_i^\pm=v_{i,n}^\pm$.
\end{proof}

\begin{lemma}\label{lem:cube}
Let $X$ be a complete geodesic Ptolemy space and let $h_1,\ldots,h_k>0$. There exists $\eta>0$, depending only on $h_1,\ldots,h_k$, such that if a closed ball $B$ of $X$ contains points satisfying \eqref{eq:table}, then $B$ contains a compact set of covering dimension at least $k$.
\end{lemma}
\begin{proof}
\textbf{Step 1.} Put $q_i=\d(v_i^+,v_i^-)/2$ and
$U_i^\pm=B(v_i^\pm,q_i)$. Clearly $U_i^+\cap U_i^-=\varnothing$. We claim that for $\eta$ sufficiently small,
\[
 B\cap\bigcap_{i=1}^k U_i^{\sigma_i}\ne\varnothing
 \qquad\text{for all }\sigma\in\{+,-\}^k .
\]
Choose $p_i=t^{k-i}/\sum_{\ell=1}^k t^{k-\ell}$ with $t>0$ sufficiently small. Since $p_i/p_j=t^{j-i}$ for $i<j$, we have
\begin{equation}\label{eq:weights}
 \sum_{i<j}p_i h_i+\sum_{i>j}p_i h_j
 =h_j+p_j\left(\sum_{i<j}t^{j-i}(h_i-h_j)-h_j\right)<h_j
 \qquad(1\leq j\leq k).
\end{equation}
Thus, for $v_i=v_i^{\sigma_i}$, \eqref{eq:table} gives $\sum_i p_i \d(v_i,v_j)<q_j$ for all $j$ once $\eta$ is small enough.

Put $w_1=v_1$. For $i\geq2$, take $w_i$ on $[w_{i-1},v_i]$ at parameter $p_i/(p_1+\cdots+p_i)$. By \eqref{eq:conv},
\[
 w_\sigma:=w_k\in B,\qquad \d(w_\sigma,z)\leq\sum_{i=1}^k p_i \d(v_i,z)\qquad(z\in X).
\]
Taking $z=v_j$ proves the claim.

\smallskip\noindent
\textbf{Step 2.} Identify $\{+,-\}^k$ with the vertices of $Q=[-1,1]^k$. We extend $f(\sigma)=w_\sigma$ to a continuous map $f:Q\to B$. Triangulate $Q$ using its vertices and take successive barycentric subdivisions. For each nonempty simplex $F$ of the current triangulation, assign to its barycenter $b_F$ an interpolation of the vertex images with equal weights as in Step~1. Make this choice once for each $F$. If $F\subset G$ and $V_F,V_G$ are their vertex sets, then
\[
 \begin{aligned}
 \d(f(b_F),f(b_G))
 &\leq\frac{1}{|V_F||V_G|}
       \sum_{u\in V_F}\sum_{v\in V_G}\d(f(u),f(v))\\
 &\leq\left(1-\frac1{|V_G|}\right)\diam f(V_G)
 \leq\frac{k}{k+1}\diam f(V_G).
 \end{aligned}
\]
Consequently the maximum diameter $D_n$ of the vertex images of a simplex at level $n$ satisfies $D_n\leq(k/(k+1))^n D_0$.

All subsequent vertex images over a simplex remain in every closed ball containing its vertex images, by \eqref{eq:conv}. At level $n$, sufficiently close points lie in simplices with a common vertex, since there are only finitely many simplices. Hence the images of any two such subdivision vertices are at distance at most $2D_n$. This proves uniform continuity on the dense set of subdivision vertices. Since $B$ is complete, $f$ extends continuously to $Q$.

\smallskip\noindent
\textbf{Step 3.} For each of the faces $Q_i^\pm=\{u\in Q:u_i=\pm1\}$, the images of its original vertices lie in a closed ball centered at $v_i^\pm$ of radius strictly less than $q_i$. Thus $f(Q_i^\pm)\subset U_i^\pm$ and
\[
 \min_{1\leq i\leq k}\operatorname{dist}(f(Q_i^+),f(Q_i^-))>0.
\]
If $\dim f(Q)<k$, a finite open cover of $f(Q)$ of mesh smaller than this minimum admits a finite open refinement of multiplicity at most $k$. Its pullback under $f$ is a finite open cover of $Q$ of multiplicity at most $k$, no member of which meets two opposite faces. By \cite[Theorem~1.7.8]{Eng}, this cover admits a closed shrinking. This contradicts the Lebesgue covering theorem \cite[Theorem~1.8.20]{Eng}. Hence $\dim f(Q)\geq k$. 
\end{proof}

\begin{proof}[Proof of Theorem~\ref{thm:dim}]
Suppose that $X$ is not $\CAT(0)$. Take $o$ as in Theorem~\ref{thm:tangent} and fix an ultratangent $Y=X_{\omega,o,\rho}$. Choose two different geodesics with the same endpoints in $Y$. At the first dyadic level where they differ we obtain two distinct midpoints of the same pair. Given $k\geq1$, take $h_1,\ldots,h_k$ from Lemma~\ref{lem:table} and $\eta$ from Lemma~\ref{lem:cube}. Choose points in $Y$ satisfying \eqref{eq:table} with error $\eta/2$.

For $\omega$-almost every $j$ the representatives satisfy \eqref{eq:table} with error $\eta$ in $(X,\rho_j^{-1}\d)$. Their distances from $o$ in the original metric are $O(\rho_j)$. Thus we may apply Lemma~\ref{lem:cube} in the rescaled metric to the closed ball $\overline B(o,2^{-k})$ of the original metric. We obtain a compact set $K_k\subset\overline B(o,2^{-k})$ with
$\dim K_k\geq k$. For any $N\geq1$,
\[
 K:=\{o\}\cup\bigcup_{k\geq N}K_k
\]
is compact, since $K_k\subset\overline B(o,2^{-k})$, and $\dim K\geq\dim K_k\geq k$ for every $k\geq N$. Taking $N$ sufficiently large gives an infinite-dimensional compact set in any prescribed neighborhood of $o$. Consequently $X$ is $\CAT(0)$ if every compact subset of $X$ is finite dimensional, in particular if $\dim X<\infty$.
\end{proof}

\subsection{Invariant flats}

We conclude with an application of Theorem~\ref{zero theorem} to the question of Foertsch and Schroeder \cite{FS} concerning crystallographic group actions.

\begin{corollary}\label{cor:flat}
Let $\Gamma$ be a discrete group with a finite-index subgroup isomorphic to $\mathbb Z^n$. Suppose that $\Gamma$ acts properly and cocompactly by isometries on a geodesic Ptolemy space $X$. Then there exists a $\Gamma$-invariant flat $F$ isometric to $\R^n$ at finite Hausdorff distance from $X$. Moreover, the nearest-point projection onto $F$ is $\Gamma$-equivariant and $1$-Lipschitz.
\end{corollary}
\begin{proof}
As observed in \cite[Section~1.1]{FS}, the space $X$ is proper. Hence it is $\CAT(0)$ by Theorem~\ref{zero theorem}.

Since $\Gamma$ is virtually $\mathbb Z^n$, it is finitely generated. By \cite[Proposition~II.6.10(2)]{BH}, every element of $\Gamma$ acts by a semisimple isometry. Thus \cite[Corollary~II.7.2(1)--(2)]{BH} yields a $\Gamma$-invariant flat $F$ isometric to $\R^n$.

Cocompactness bounds the $\Gamma$-invariant function $\d(\cdot,F)$ on $X$. The last assertion follows from the uniqueness of the nearest-point projection and \cite[Proposition~II.2.4]{BH}.
\end{proof}

 \section*{Acknowledgements}

 The author would like to thank Professor Alexander Lytchak for his valuable comments on an earlier version of this manuscript and for bringing the work of Lebedeva, Petrunin and Zolotov \cite{LPZ} to his attention. The author is also grateful to his colleagues Felix Rott and Matteo Zanardini for helpful discussions.

 The AI tool ChatGPT (OpenAI) was used in exploring and refining proof strategies and in the preparation of this manuscript. The author has carefully reviewed all AI-assisted content and takes full responsibility for the final manuscript.

\end{document}